\documentclass[a4paper,UKenglish,cleveref,autoref,thm-restate]{lipics-v2021}

\title{Hamilton Cycles on 2-Associahedra via Phase-Switching Edges}

\author{Spencer Backman}{Department of Mathematics and Statistics, University of Vermont, the United States}{Spencer.Backman@uvm.edu}{0009-0003-8957-9134}{Simons Collaboration Gift \#854037 and U.S. National Science Foundation (NSF), Grant DMS-2246967}

\author{Hung P. Hoang}{Algorithms and Complexity Group, Faculty of Informatics, TU Wien, Austria}{phoang@ac.tuwien.ac.at}{https://orcid.org/0000-0001-7883-4134}{Austrian Science Foundation (FWF), projects 10.55776/Y1329 and ESP1136425}

\author{Daria Poliakova}{Department of Mathematics, University of Hamburg, Germany}{daria.poliakova@uni-hamburg.de}{0000-0002-7027-7756}{Deutsche Forschungsgemeinschaft
(DFG, German Research Foundation), SFB-Gesch\"{a}ftszeichen 1624 -- Projektnummer 506632645}

\authorrunning{S. Backman, H.\,P. Hoang, and D. Poliakova}

\Copyright{Spencer Backman, Hung P. Hoang, Daria Poliakova}



\category{}

\relatedversion{}

\acknowledgements{
We would like to thank Vincent Pilaud for sharing his code for generating 2-associahedra, which we used to conduct experiments.
We also thank CIRM and the organizers of the research school ``Beyond Permutahedra and Associahedra'', held in December 2025, for providing an excellent working environment.
This research was partially conducted during the Intensive Research Program on Combinatorial Geometries and Geometric Combinatorics, held at the Centre de Recerca Matemàtica in October-November 2025, and funded by the Severo Ochoa and María de Maeztu Program for Centers and Units of Excellence in R\&D (CEX2020-001084-M), the Institute de Matemàtica de la Universitat de Barcelona, and the Spanish projects PID2022-137283NB-C21 and RED2024-153572-T of MICIU/AEI/10.13039/501100011033.
}

\hideLIPIcs
\nolinenumbers

\usepackage{enumitem}
\usepackage{tikz}
\usepackage{mdframed}
\usepackage{xpatch}
\usepackage{xparse}

\newcommand{\assocface}[3][black]{%
    \begin{scope}[shift={#2},color=#1]
        \draw[line width=0.4pt] (0,-0.45)--(0,0.45);
        \if\relax\detokenize{#3}\relax\else
            \foreach \lo/\hi in {#3}{%
                \pgfmathsetmacro{\halfwidth}{0.12+0.055*(\hi-\lo-1)}
                \pgfmathsetmacro{\padding}{0.055+0.035*(\hi-\lo-1)}
                \draw[line width=0.45pt]
                    (-\halfwidth,{0.2*(\lo-2.5)-\padding}) rectangle
                    ( \halfwidth,{0.2*(\hi-2.5)+\padding});
            }%
        \fi
        \foreach \i in {1,...,4}{%
            \fill (0,{0.2*(\i-2.5)}) circle[radius=0.035cm];
        }%
    \end{scope}%
}

\newcommand{\twoassocface}[4][black]{%
    \begin{scope}[shift={#2},color=#1]
        \draw[line width=0.4pt] (-0.10,-0.39)--(-0.10,0.39);
        \draw[line width=0.4pt] ( 0.10,-0.39)--( 0.10,0.39);
        \if\relax\detokenize{#4}\relax\else
            \foreach \lineset/\lo/\hi in {#4}{%
                \ifnum\lineset=12\relax
                    \pgfmathsetmacro{\halfwidth}{0.16+0.04*min(1,\hi-\lo)}
                    \pgfmathsetmacro{\padding}{0.058+0.035*min(1,\hi-\lo)}
                    \def\boxcenter{0}
                \else
                    \def\halfwidth{0.065}
                    \def\padding{0.052}
                    \ifnum\lineset=1\relax\def\boxcenter{-0.10}\else\def\boxcenter{0.10}\fi
                \fi
                \draw[line width=0.45pt]
                    ({\boxcenter-\halfwidth},{0.22*(\lo-2)-\padding}) rectangle
                    ({\boxcenter+\halfwidth},{0.22*(\hi-2)+\padding});
            }%
        \fi
        \foreach \slot [count=\pointindex] in {#3}{%
            \ifnum\pointindex=3\relax\def\pointx{0.10}\else\def\pointx{-0.10}\fi
            \fill (\pointx,{0.22*(\slot-2)}) circle[radius=0.035cm];
        }%
    \end{scope}%
}

\newcommand{\figAssoc}[1][]{%
    \begin{tikzpicture}[line cap=butt,line join=miter, #1]
        \def\polyradius{1.35}
        \def\vertexradius{2.00}
        \def\edgeradius{1.75}
        \draw[line width=0.65pt]
            (90:\polyradius)--(18:\polyradius)--(-54:\polyradius)--
            (-126:\polyradius)--(162:\polyradius)--cycle;
    
        \assocface{(90:\vertexradius)}{1/2,1/3}
        \assocface{(18:\vertexradius)}{2/3,1/3}
        \assocface{(-54:\vertexradius)}{2/3,2/4}
        \assocface{(-126:\vertexradius)}{3/4,2/4}
        \assocface{(162:\vertexradius)}{1/2,3/4}
    
        \assocface[black!50]{(54:\edgeradius)}{1/3}
        \assocface[black!50]{(-18:\edgeradius)}{2/3}
        \assocface[black!50]{(-90:\edgeradius)}{2/4}
        \assocface[black!50]{(-162:\edgeradius)}{3/4}
        \assocface[black!50]{(126:\edgeradius)}{1/2}
    
        \assocface{(0,0)}{}
    \end{tikzpicture}%
}

\newcommand{\figTwoAssoc}[1][]{%
    \begin{tikzpicture}[line cap=butt,line join=miter, #1]
        \def\polyradius{1.6}
        \def\vertexradius{2.10}
        \def\edgeradius{2.03}
        \draw[line width=0.65pt]
            (112.5:\polyradius)--(67.5:\polyradius)--(22.5:\polyradius)--
            (-22.5:\polyradius)--(-67.5:\polyradius)--(-112.5:\polyradius)--
            (-157.5:\polyradius)--(157.5:\polyradius)--cycle;
    
        \twoassocface{(112.5:\vertexradius)}{2,3,1}{12/1/1,12/2/2,12/3/3,12/1/2}
        \twoassocface{(67.5:\vertexradius)}{2,3,1}{12/1/1,12/2/2,12/3/3,12/2/3}
        \twoassocface{(22.5:\vertexradius)}{2,3,1}{12/1/1,12/2/3,1/2/3}
        \twoassocface{(-22.5:\vertexradius)}{1,2,3}{12/1/2,12/3/3,1/1/2}
        \twoassocface{(-67.5:\vertexradius)}{1,2,3}{12/1/1,12/2/2,12/3/3,12/1/2}
        \twoassocface{(-112.5:\vertexradius)}{1,2,3}{12/1/1,12/2/2,12/3/3,12/2/3}
        \twoassocface{(-157.5:\vertexradius)}{1,3,2}{12/1/1,12/2/2,12/3/3,12/2/3}
        \twoassocface{(157.5:\vertexradius)}{1,3,2}{12/1/1,12/2/2,12/3/3,12/1/2}
    
        \twoassocface[black!50]{(90:\edgeradius)}{2,3,1}{12/1/1,12/2/2,12/3/3}
        \twoassocface[black!50]{(45:\edgeradius)}{2,3,1}{12/1/1,12/2/3}
        \twoassocface[black!50]{(0:\edgeradius)}{1,3,2}{1/1/3}
        \twoassocface[black!50]{(-45:\edgeradius)}{1,2,3}{12/1/2,12/3/3}
        \twoassocface[black!50]{(-90:\edgeradius)}{1,2,3}{12/1/1,12/2/2,12/3/3}
        \twoassocface[black!50]{(-135:\edgeradius)}{1.5,2.5,2.5}{12/1.5/1.5,12/2.5/2.5}
        \twoassocface[black!50]{(180:\edgeradius)}{1,3,2}{12/1/1,12/2/2,12/3/3}
        \twoassocface[black!50]{(135:\edgeradius)}{1.5,2.5,1.5}{12/1.5/1.5,12/2.5/2.5}
    
        \twoassocface[black!100]{(0,0)}{1,2,3}{}
    \end{tikzpicture}
}

\newcommand{\figTreeRep}[1][]{%
    \begin{tikzpicture}[line cap=butt,line join=miter,
        treenode/.style={font=\scriptsize,inner sep=1.5pt},
        blocklabel/.style={font=\scriptsize,fill=white,inner sep=1pt},
        treeedge/.style={line width=0.45pt},#1]
        \begin{scope}
            \foreach \x/\i in {0.55/1,1.35/2,2.15/3}{%
                \draw[line width=0.4pt] (\x,-0.65)--(\x,3.00);
                \node[font=\scriptsize,above] at (\x,3.00) {$\ell_{\i}$};
            }
            \draw[line width=0.55pt] (0.05,-0.43) rectangle (2.65,1.82);
            \draw[line width=0.55pt] (0.24,-0.21) rectangle (2.46,0.21);
            \draw[line width=0.55pt] (0.24,0.72) rectangle (2.46,1.58);
            \draw[line width=0.55pt] (1.16,0.93) rectangle (2.34,1.37);
            \draw[line width=0.55pt] (0.24,2.23) rectangle (2.46,2.67);
            \node[blocklabel] at (0.94,0.21) {$D_1$};
            \node[blocklabel] at (0.94,1.58) {$D_2$};
            \node[blocklabel] at (0.94,2.67) {$D_3$};
            \node[blocklabel] at (0.32,1.82) {$D_4$};
            \node[blocklabel] at (1.75,1.37) {$D_5$};
            \fill (0.55,0) circle[radius=0.045cm];
            \fill (1.35,1.15) circle[radius=0.045cm];
            \fill (0.55,2.45) circle[radius=0.045cm];
            \node[font=\scriptsize,anchor=west,inner sep=2pt] at (0.55,0) {$p_1$};
            \node[font=\scriptsize,anchor=west,inner sep=2pt] at (1.35,1.15) {$q$};
            \node[font=\scriptsize,anchor=west,inner sep=2pt] at (0.55,2.45) {$p_2$};
        \end{scope}

        \node[treenode] (troot) at (4.65,3.00) {$\mathcal L$};
        \node[treenode] (t1) at (3.72,2.00) {$\{\ell_1\}$};
        \node[treenode] (t23) at (5.22,2.00) {$\{\ell_2,\ell_3\}$};
        \node[treenode] (t2) at (4.65,1.00) {$\{\ell_2\}$};
        \node[treenode] (t3) at (5.79,1.00) {$\{\ell_3\}$};
        \draw[treeedge] (troot)--(t1) (troot)--(t23) (t23)--(t2) (t23)--(t3);

        \node[treenode] (sroot) at (9.58,3.00) {$(\mathcal L,\{p_1,p_2,q\})$};
        \node[treenode] (s4) at (8.36,2.15) {$D_4=(\mathcal L,\{p_1,q\})$};
        \node[treenode] (s3) at (11.70,2.15) {$D_3=(\mathcal L,\{p_2\})$};
        \node[treenode] (s1) at (7.20,1.28) {$D_1=(\mathcal L,\{p_1\})$};
        \node[treenode] (s2) at (9.52,1.28) {$D_2=(\mathcal L,\{q\})$};
        \node[treenode] (sleaf2) at (11.70,1.28) {$(\{\ell_1\},\{p_2\})$};
        \node[treenode] (sleaf1) at (7.20,0.41) {$(\{\ell_1\},\{p_1\})$};
        \node[treenode] (s5) at (9.52,0.41) {$D_5=(\{\ell_2,\ell_3\},\{q\})$};
        \node[treenode] (sleafq) at (9.52,-0.46) {$(\{\ell_2\},\{q\})$};
        \draw[treeedge] (sroot)--(s4) (sroot)--(s3)
            (s4)--(s1) (s4)--(s2) (s3)--(sleaf2)
            (s1)--(sleaf1) (s2)--(s5) (s5)--(sleafq);

        \node[font=\small] at (1.35,-1.10) {$B$};
        \node[font=\small] at (4.65,-1.10) {$T_B$};
        \node[font=\small] at (9.58,-1.10) {$S_B$};
    \end{tikzpicture}%
}

\newcommand{\figProjWalk}[1][]{%
    \begin{tikzpicture}[line cap=butt,line join=miter,
        projblock/.style={line width=0.55pt},
        projline/.style={line width=0.4pt},
        projlabel/.style={font=\scriptsize,fill=white,inner sep=1pt},
        projtree/.style={font=\small,inner sep=2pt},
        projedge/.style={line width=0.45pt},
        projoutside/.style={black!35,dashed,line width=0.45pt},
        projwalk/.style={->,black!75,line width=0.9pt,rounded corners=3pt},
        projstep/.style={circle,draw=black!75,fill=white,font=\scriptsize,inner sep=0pt,minimum size=4.4mm},#1]
        \begin{scope}
            \foreach \x/\i in {0.55/1,1.35/2,2.15/3}{%
                \draw[projline] (\x,-0.65)--(\x,3.00);
                \node[font=\scriptsize,above] at (\x,3.00) {$\ell_{\i}$};
            }
            \draw[projblock] (0.05,-0.43) rectangle (2.65,1.82); 
            \draw[projblock] (0.24,-0.21) rectangle (2.46,0.21); 
            \draw[projblock] (0.24,0.72) rectangle (2.46,1.58);  
            \draw[projblock] (1.16,0.93) rectangle (2.34,1.37);  
            \draw[projblock] (0.24,2.23) rectangle (2.46,2.67);  
            \node[projlabel] at (0.94,0.21) {$D_1$};
            \node[projlabel] at (0.94,1.58) {$D_2$};
            \node[projlabel] at (0.94,2.67) {$D_3$};
            \node[projlabel] at (0.32,1.82) {$D_4$};
            \node[projlabel] at (1.75,1.37) {$D_5$};
            \foreach \x/\y/\p in {0.55/0/p_1,1.35/1.15/q,0.55/2.45/p_2}{%
                \fill (\x,\y) circle[radius=0.045cm];
                \node[font=\scriptsize,anchor=west,inner sep=2pt] at (\x,\y) {$\p$};
            }
            \node[font=\small] at (1.35,-1.15) {$\bar B$};
        \end{scope}

        \node[projtree] (prroot) at (7.35,3.05) {$D_0$};
        \node[projtree] (prfour) at (5.55,2.15) {$D_4$};
        \node[projtree] (prthree) at (9.15,2.15) {$D_3$};
        \node[projtree] (prone) at (4.25,1.20) {$D_1$};
        \node[projtree] (prtwo) at (6.40,1.20) {$D_2$};
        \node[projtree] (prfive) at (6.40,0.27) {$D_5$};
        \node[projtree] (prq) at (6.40,-0.66) {$D_q$};
        \node[projtree,text=black!35] (prp1) at (4.25,0.27) {$p_1$};
        \node[projtree,text=black!35] (prp2) at (9.15,1.20) {$p_2$};
        \draw[projedge] (prroot)--(prfour) (prroot)--(prthree)
            (prfour)--(prone) (prfour)--(prtwo) (prtwo)--(prfive) (prfive)--(prq);
        \draw[projoutside] (prone)--(prp1) (prthree)--(prp2);

        \node[projstep] (prw1) at (6.99,-0.66) {1};
        \node[projstep] (prw2) at (6.99,0.27) {2};
        \node[projstep] (prw3) at (6.99,1.20) {3};
        \node[projstep] (prw4) at (6.11,2.15) {4};
        \node[projstep] (prw5) at (8.57,2.15) {5};
        \node[projstep] (prw6) at (9.73,2.15) {6};
        \node[projstep] (prw7) at (7.95,3.05) {7};
        \draw[projwalk] (prw1)--(prw2);
        \draw[projwalk] (prw2)--(prw3);
        \draw[projwalk] (prw3)--(prw4);
        \draw[projwalk] (prw4)--(7.35,2.67)--(prw5);
        \draw[projwalk] (prw5.south)--(8.57,1.72)--(9.73,1.72)--(prw6.south);
        \draw[projwalk] (prw6)--(prw7);
        \node[font=\scriptsize,anchor=west] at (7.26,-0.66) {start};
        \node[font=\scriptsize,anchor=west] at (8.22,3.05) {end};
        \node[font=\small] at (7.0,-1.15) {$S_{\bar B}$};
    \end{tikzpicture}%
}

\newcommand{\projLift}[3]{%
    \pgfmathsetmacro{\projshift}{(#1-1)*1.85}%
    \begin{scope}[xshift=\projshift cm]
        \foreach \i in {1,2,3}{%
            \draw[projline] ({0.47*(\i-1)},-0.32)--({0.47*(\i-1)},2.12);
        }
        \foreach \leftline/\rightline/\lowpoint/\highpoint/\depth in {#2}{%
            \pgfmathsetmacro{\projpadding}{0.045+0.052*\depth}%
            \draw[projblock]
                ({0.47*(\leftline-1)-\projpadding},{0.6*(\lowpoint-1)-\projpadding}) rectangle
                ({0.47*(\rightline-1)+\projpadding},{0.6*(\highpoint-1)+\projpadding});
        }
        \foreach \line/\heightindex/\isnew in {#3}{%
            \ifnum\isnew=1\relax
                \draw[fill=white,line width=0.5pt] ({0.47*(\line-1)},{0.6*(\heightindex-1)}) circle[radius=0.045cm];
            \else
                \fill ({0.47*(\line-1)},{0.6*(\heightindex-1)}) circle[radius=0.045cm];
            \fi
        }
        \node[projstep] (prlift#1) at (0.47,-0.68) {#1};
    \end{scope}%
}

\newcommand{\figProjFiber}[1][]{%
    \begin{tikzpicture}[line cap=butt,line join=miter,
        projline/.style={line width=0.4pt},
        projblock/.style={line width=0.55pt},
        projstep/.style={circle,draw=black!75,fill=white,font=\scriptsize,inner sep=0pt,minimum size=4.4mm},#1]
        \projLift{1}{1/3/1/3/4,1/3/1/1/1,1/3/2/3/3,2/3/2/3/2,2/2/2/3/1,1/3/4/4/1}{1/1/0,2/2/0,2/3/1,1/4/0}
        \projLift{2}{1/3/1/3/4,1/3/1/1/1,1/3/2/3/3,2/3/2/3/2,2/3/2/2/1,2/3/3/3/1,1/3/4/4/1}{1/1/0,2/2/0,2/3/1,1/4/0}
        \projLift{3}{1/3/1/3/4,1/3/1/1/1,1/3/2/3/3,1/3/2/2/2,2/3/2/2/1,1/3/3/3/2,2/3/3/3/1,1/3/4/4/1}{1/1/0,2/2/0,2/3/1,1/4/0}
        \projLift{4}{1/3/1/3/4,1/3/1/2/3,1/3/1/1/1,1/3/2/2/2,2/3/2/2/1,1/3/3/3/2,2/3/3/3/1,1/3/4/4/1}{1/1/0,2/2/0,2/3/1,1/4/0}
        \projLift{5}{1/3/1/2/3,1/3/1/1/1,1/3/2/2/2,2/3/2/2/1,1/3/3/4/3,1/3/3/3/2,2/3/3/3/1,1/3/4/4/1}{1/1/0,2/2/0,2/3/1,1/4/0}
        \projLift{6}{1/3/1/2/3,1/3/1/1/1,1/3/2/2/2,2/3/2/2/1,1/3/3/4/3,1/3/3/3/1,1/3/4/4/2,2/3/4/4/1}{1/1/0,2/2/0,1/3/0,2/4/1}
        \projLift{7}{1/3/1/3/4,1/3/1/2/3,1/3/1/1/1,1/3/2/2/2,2/3/2/2/1,1/3/3/3/1,1/3/4/4/2,2/3/4/4/1}{1/1/0,2/2/0,1/3/0,2/4/1}
        \foreach \i/\j in {1/2,2/3,3/4,4/5,5/6,6/7}{%
            \draw[->,line width=0.65pt] (prlift\i)--(prlift\j);
        }
    \end{tikzpicture}%
}

\newcommand{\figFourFlips}[1][]{\figFourFlipsInternal{#1}{1}}

\newcommand{\figFourFlipsInternal}[2]{%
    \begin{tikzpicture}[line cap=butt,line join=miter,
        fline/.style={line width=0.4pt},
        fblock/.style={line width=0.55pt},
        fpoint/.style={circle,fill=black,inner sep=0pt,minimum size=2.7pt},
        fpointlabel/.style={font=\scriptsize,anchor=west,inner sep=2pt},
        flinelabel/.style={font=\scriptsize,above,inner sep=1pt},
        ftitle/.style={font=\small\bfseries},
        ftree/.style={font=\scriptsize,inner sep=1.5pt},
        fedge/.style={line width=0.45pt},
        farrow/.style={<->,line width=0.55pt},#1]
        \ifnum#2=1\relax
            \def\fliprowgap{5.35}%
        \else
            \def\fliprowgap{3.05}%
        \fi

        \begin{scope}
            \node[ftitle] at (3.05,1.58) {Point reassociation};
            \foreach \x in {1.50,4.60}{%
                \draw[fline] (\x,-0.98)--(\x,0.98);
                \node[flinelabel] at (\x,0.98) {$\ell_1$};
            }
            \draw[fblock] (1.20,-0.78) rectangle (1.80,0.18);
            \draw[fblock] (4.30,-0.18) rectangle (4.90,0.78);
            \foreach \x in {1.50,4.60}{%
                \foreach \y/\name in {-0.60/p,0/q,0.60/r}{%
                    \node[fpoint] at (\x,\y) {};
                    \node[fpointlabel] at (\x,\y) {$\name$};
                }
            }
            \draw[farrow] (2.66,0)--(3.44,0);
            \ifnum#2=1\relax
                \node[ftree] (aroot) at (1.50,-1.47) {$(1,pqr)$};
                \node[ftree] (apq) at (0.94,-2.18) {$(1,pq)$};
                \node[ftree] (ar) at (2.24,-2.18) {$(1,r)$};
                \node[ftree] (ap) at (0.47,-2.89) {$(1,p)$};
                \node[ftree] (aq) at (1.42,-2.89) {$(1,q)$};
                \draw[fedge] (aroot)--(apq) (aroot)--(ar) (apq)--(ap) (apq)--(aq);
                \node[ftree] (aroot2) at (4.60,-1.47) {$(1,pqr)$};
                \node[ftree] (ap2) at (3.86,-2.18) {$(1,p)$};
                \node[ftree] (aqr2) at (5.16,-2.18) {$(1,qr)$};
                \node[ftree] (aq2) at (4.68,-2.89) {$(1,q)$};
                \node[ftree] (ar2) at (5.63,-2.89) {$(1,r)$};
                \draw[fedge] (aroot2)--(ap2) (aroot2)--(aqr2) (aqr2)--(aq2) (aqr2)--(ar2);
                \draw[farrow] (2.66,-2.18)--(3.44,-2.18);
            \fi
        \end{scope}

        \begin{scope}[xshift=6.55cm]
            \node[ftitle] at (3.05,1.58) {Point--line interchange};
            \foreach \x/\i in {1.14/1,1.86/2,4.24/1,4.96/2}{%
                \draw[fline] (\x,-0.98)--(\x,0.98);
                \node[flinelabel] at (\x,0.98) {$\ell_\i$};
            }
            \draw[fblock] (0.86,-0.66) rectangle (1.44,0.66);
            \draw[fblock] (3.96,-0.66) rectangle (5.24,-0.24);
            \draw[fblock] (3.96,0.24) rectangle (5.24,0.66);
            \foreach \x in {1.14,4.24}{%
                \foreach \y/\name in {-0.45/p,0.45/q}{%
                    \node[fpoint] at (\x,\y) {};
                    \node[fpointlabel] at (\x,\y) {$\name$};
                }
            }
            \draw[farrow] (2.66,0)--(3.44,0);
            \ifnum#2=1\relax
                \node[ftree] (broot) at (1.50,-1.47) {$(12,pq)$};
                \node[ftree] (bpq) at (1.50,-2.18) {$(1,pq)$};
                \node[ftree] (bp) at (0.91,-2.89) {$(1,p)$};
                \node[ftree] (bq) at (2.09,-2.89) {$(1,q)$};
                \draw[fedge] (broot)--(bpq) (bpq)--(bp) (bpq)--(bq);
                \node[ftree] (broot2) at (4.60,-1.47) {$(12,pq)$};
                \node[ftree] (bp12) at (4.01,-2.18) {$(12,p)$};
                \node[ftree] (bq12) at (5.19,-2.18) {$(12,q)$};
                \node[ftree] (bp2) at (4.01,-2.89) {$(1,p)$};
                \node[ftree] (bq2) at (5.19,-2.89) {$(1,q)$};
                \draw[fedge] (broot2)--(bp12) (broot2)--(bq12) (bp12)--(bp2) (bq12)--(bq2);
                \draw[farrow] (2.66,-2.18)--(3.44,-2.18);
            \fi
        \end{scope}

        \begin{scope}[yshift=-\fliprowgap cm]
            \node[ftitle] at (3.05,1.58) {Height swap};
            \foreach \x/\i in {1.14/1,1.86/2,4.24/1,4.96/2}{%
                \draw[fline] (\x,-0.98)--(\x,0.98);
                \node[flinelabel] at (\x,0.98) {$\ell_\i$};
            }
            \foreach \x in {1.50,4.60}{%
                \draw[fblock] ({\x-0.64},-0.66) rectangle ({\x+0.64},-0.24);
                \draw[fblock] ({\x-0.64},0.24) rectangle ({\x+0.64},0.66);
            }
            \foreach \x/\y/\name in {1.14/-0.45/p,1.86/0.45/q,4.24/0.45/p,4.96/-0.45/q}{%
                \node[fpoint] at (\x,\y) {};
                \node[fpointlabel] at (\x,\y) {$\name$};
            }
            \draw[farrow] (2.66,0)--(3.44,0);
            \ifnum#2=1\relax
                \node[ftree] (croot) at (1.50,-1.47) {$(12,pq)$};
                \node[ftree] (cp12) at (0.91,-2.18) {$(12,p)$};
                \node[ftree] (cq12) at (2.09,-2.18) {$(12,q)$};
                \node[ftree] (cp) at (0.91,-2.89) {$(1,p)$};
                \node[ftree] (cq) at (2.09,-2.89) {$(2,q)$};
                \draw[fedge] (croot)--(cp12) (croot)--(cq12) (cp12)--(cp) (cq12)--(cq);
                \node[ftree] (croot2) at (4.60,-1.47) {$(12,pq)$};
                \node[ftree] (cq122) at (4.01,-2.18) {$(12,q)$};
                \node[ftree] (cp122) at (5.19,-2.18) {$(12,p)$};
                \node[ftree] (cq2) at (4.01,-2.89) {$(2,q)$};
                \node[ftree] (cp2) at (5.19,-2.89) {$(1,p)$};
                \draw[fedge] (croot2)--(cq122) (croot2)--(cp122) (cq122)--(cq2) (cp122)--(cp2);
                \draw[farrow] (2.66,-2.18)--(3.44,-2.18);
            \fi
        \end{scope}

        \begin{scope}[xshift=6.55cm,yshift=-\fliprowgap cm]
            \node[ftitle] at (3.05,1.58) {Line reassociation};
            \foreach \x/\i in {0.92/1,1.50/2,2.08/3,4.02/1,4.60/2,5.18/3}{%
                \draw[fline] (\x,-0.98)--(\x,0.98);
                \node[flinelabel] at (\x,0.98) {$\ell_\i$};
            }
            \draw[fblock] (0.67,-0.23) rectangle (1.77,0.23);
            \draw[fblock] (4.33,-0.23) rectangle (5.43,0.23);
            \foreach \x in {1.50,4.60}{%
                \node[fpoint] at (\x,0) {};
                \node[fpointlabel] at (\x,0) {$p$};
            }
            \draw[farrow] (2.66,0)--(3.44,0);
            \ifnum#2=1\relax
                \node[ftree] (dt) at (0.82,-1.47) {$123$};
                \node[ftree] (dt12) at (0.49,-2.18) {$12$};
                \node[ftree] (dt3) at (1.20,-2.18) {$3$};
                \node[ftree] (dt1) at (0.22,-2.89) {$1$};
                \node[ftree] (dt2) at (0.76,-2.89) {$2$};
                \draw[fedge] (dt)--(dt12) (dt)--(dt3) (dt12)--(dt1) (dt12)--(dt2);
                \node[ftree] (ds) at (2.01,-1.47) {$(123,p)$};
                \node[ftree] (ds12) at (2.01,-2.18) {$(12,p)$};
                \node[ftree] (ds2) at (2.01,-2.89) {$(2,p)$};
                \draw[fedge] (ds)--(ds12) (ds12)--(ds2);
                \node[ftree] at (0.82,-3.33) {$T$};
                \node[ftree] at (2.01,-3.33) {$S$};
                \node[ftree] (dtnew) at (4.00,-1.47) {$123$};
                \node[ftree] (dtnew1) at (3.62,-2.18) {$1$};
                \node[ftree] (dtnew23) at (4.33,-2.18) {$23$};
                \node[ftree] (dtnew2) at (4.06,-2.89) {$2$};
                \node[ftree] (dtnew3) at (4.60,-2.89) {$3$};
                \draw[fedge] (dtnew)--(dtnew1) (dtnew)--(dtnew23) (dtnew23)--(dtnew2) (dtnew23)--(dtnew3);
                \node[ftree] (dsnew) at (5.23,-1.47) {$(123,p)$};
                \node[ftree] (dsnew23) at (5.23,-2.18) {$(23,p)$};
                \node[ftree] (dsnew2) at (5.23,-2.89) {$(2,p)$};
                \draw[fedge] (dsnew)--(dsnew23) (dsnew23)--(dsnew2);
                \node[ftree] at (4.00,-3.33) {$T$};
                \node[ftree] at (5.23,-3.33) {$S$};
                \draw[farrow] (2.66,-2.18)--(3.44,-2.18);
            \fi
        \end{scope}
    \end{tikzpicture}%
}

\newcommand{\concenDiagram}[6]{%
    \begin{tikzpicture}[x=0.42cm,y=0.36cm,baseline=(current bounding box.center),line cap=butt,line join=miter]
        \pgfmathsetmacro{\concenbottom}{ifthenelse(#1==4,-1.02,-0.55)}%
        \path[use as bounding box] (-0.44,\concenbottom) rectangle ({#1-1+0.44},{#3-1+0.55});
        \foreach \i in {1,...,#1}{%
            \draw[line width=0.38pt] ({\i-1},\concenbottom)--({\i-1},{#3-1+0.55});
        }%
        \if\relax\detokenize{#5}\relax\else
            \foreach \conleft/\conright/\conlow/\conhigh/\conrank in {#5}{%
                \pgfmathsetmacro{\concenpad}{0.085+0.095*\conrank}%
                \draw[line width=0.46pt] ({\conleft-1-\concenpad},{\conlow-1-\concenpad}) rectangle ({\conright-1+\concenpad},{\conhigh-1+\concenpad});
            }%
        \fi
        \if\relax\detokenize{#6}\relax\else
            \foreach \conleft/\conright in {#6}{%
                \draw[line width=0.46pt] ({\conleft-1-0.14},-0.87) rectangle ({\conright-1+0.14},-0.56);
            }%
        \fi
        \foreach \i in {1,...,#3}{%
            \ifnum\i=#4\relax
                \draw[fill=white,line width=0.48pt] ({#2-1},{\i-1}) circle[radius=0.041cm];
            \else
                \fill ({#2-1},{\i-1}) circle[radius=0.041cm];
            \fi
        }%
    \end{tikzpicture}%
}

\newcommand{\figTwoPointIso}[1][]{%
    \begin{tikzpicture}[line cap=round,line join=round,
        isoedge/.style={draw=black,line width=0.65pt},
        isointerchange/.style={isoedge,dashed},
        isobox/.style={draw=black,line width=0.46pt},
        isoline/.style={draw=black,line width=0.36pt},
        #1]
        \newcommand{\isotwopoints}[2]{%
            \begin{scope}[shift={(##1)}]
                \foreach \x in {-0.30,0,0.30}{%
                    \draw[isoline] (\x,-0.57)--(\x,0.57);
                }
                \foreach \xl/\yb/\xr/\yt in {##2}{%
                    \draw[isobox] (\xl,\yb) rectangle (\xr,\yt);
                }
                \fill (-0.30,-0.24) circle[radius=0.037cm];
                \fill (-0.30,0.24) circle[radius=0.037cm];
            \end{scope}%
        }
        \newcommand{\isoemptylines}[2]{%
            \begin{scope}[shift={(##1)}]
                \draw[isoline,red] (-0.45,-0.57)--(-0.45,0.57);
                \foreach \x in {-0.15,0.15,0.45}{%
                    \draw[isoline] (\x,-0.57)--(\x,0.57);
                }
                \foreach \lo/\hi in {##2}{%
                    \pgfmathsetmacro{\isopadx}{0.050+0.027*(\hi-\lo-1)}
                    \pgfmathsetmacro{\isopady}{0.22+0.15*(\hi-\lo-1)}
                    \draw[isobox] ({0.30*(\lo-1.5)-\isopadx},-\isopady)
                        rectangle ({0.30*(\hi-1.5)+\isopadx},\isopady);
                }
            \end{scope}%
        }
        \def\isogradius{1.34}
        \def\isodradius{2.18}
        \foreach \prefix/\offset in {u/0,v/5.95}{%
            \begin{scope}[xshift=\offset cm]
                \foreach \name/\angle in {A/90,B/18,C/-54,D/-126,E/162}{%
                    \coordinate (\prefix\name) at (\angle:\isogradius);
                    \coordinate (\prefix\name d) at (\angle:\isodradius);
                }
                \draw[isointerchange] (\prefix A)--(\prefix B)--(\prefix C);
                \draw[isoedge] (\prefix C)--(\prefix D);
                \draw[isointerchange] (\prefix D)--(\prefix E);
                \draw[isoedge] (\prefix E)--(\prefix A);
                \foreach \name in {A,B,C,D,E}{\fill (\prefix\name) circle[radius=0.023cm];}
            \end{scope}%
        }
        \isotwopoints{uAd}{-0.39/-0.35/-0.21/0.35,-0.43/-0.46/0.11/0.46}
        \isotwopoints{uBd}{-0.36/-0.33/0.06/-0.15,-0.36/0.15/0.06/0.33,-0.43/-0.46/0.13/0.46}
        \isotwopoints{uCd}{-0.36/-0.33/0.06/-0.15,-0.36/0.15/0.06/0.33,-0.41/-0.43/0.39/-0.09,-0.41/0.09/0.39/0.43}
        \isotwopoints{uDd}{-0.41/-0.43/0.39/-0.09,-0.41/0.09/0.39/0.43,-0.05/-0.052/0.35/0.052}
        \isotwopoints{uEd}{-0.39/-0.35/-0.21/0.35,-0.05/-0.22/0.35/0.22}
        \isoemptylines{vAd}{0/1,0/2}
        \isoemptylines{vBd}{1/2,0/2}
        \isoemptylines{vCd}{1/2,1/3}
        \isoemptylines{vDd}{2/3,1/3}
        \isoemptylines{vEd}{0/1,2/3}
        \node[font=\normalsize] at (0,0) {$\mathcal A_{(2,0,0)}$};
        \node[font=\normalsize] at (5.95,0) {$\mathcal A_4$};
        \node[font=\large] at (2.975,0) {$\cong$};
    \end{tikzpicture}%
}

\definecolor{darkblue}{rgb}{0,0,0.7}
\newcommand{\defn}[1]{\textsl{\color{darkblue} #1}}

\theoremstyle{plain}
\newtheorem{restatedtheorem}{Theorem}
\newenvironment{theoremrestatement}[1]{\renewcommand{\therestatedtheorem}{\ref{#1}}\begin{restatedtheorem}}{\end{restatedtheorem}}

\NewDocumentEnvironment{algo}{g g}{\IfValueT{#1}{{\bfseries #1}\IfValueT{#2}{ {\itshape (#2)}}.\space}\ignorespaces}{}

\makeatletter
\xpatchcmd{\endmdframed}
  {\aftergroup\endmdf@trivlist\color@endgroup}
  {\endmdf@trivlist\color@endgroup\@doendpe}
  {}{}
\makeatother

\surroundwithmdframed[linecolor=black,linewidth=1pt,skipabove=2mm,skipbelow=2mm,leftmargin=0mm,rightmargin=0mm,innerleftmargin=2mm,innerrightmargin=2mm,innertopmargin=2mm,innerbottommargin=2mm]{algo}

\newcommand\cA{\mathcal{A}}

\newcommand\cC{\mathcal{C}}

\newcommand\cL{\mathcal{L}}

\newcommand\cP{\mathcal{P}}

\newcommand\Cat{\mathrm{Cat}}
\newcommand{\vect}[1]{\mathbf{#1}}

\begin{document}

\maketitle

\begin{abstract}
    The classical associahedron is a polytope whose faces encode compatible bracketings of a linearly ordered set, or, equivalently, nested collisions of ordered points on a line.
    The 2-associahedra generalize this picture to arrangements of ordered parallel lines, each carrying a sequence of ordered points, with faces recording compatible collisions of both points and lines.
    We prove that the 1-skeleton of every 2-associahedron is Hamiltonian (i.e., it contains a spanning cycle).
    In particular, our result establishes Hamiltonicity for the multiplihedra as special cases of 2-associahedra.
    Our proof is constructive and yields a history-free generation algorithm for cyclic Gray codes in which consecutive maximal 2-bracketings differ by a single flip.
    Building on the zigzag framework of Hartung, Hoang, Mütze, and Williams (SODA 2020), we introduce phase-switching edges as a general technique for overcoming the parity obstruction to closing a recursively constructed Hamilton path into a cycle.
    As a simpler illustration of the method, we also recover the Hamiltonicity of the classical associahedron, giving an alternative constructive proof within the zigzag framework.
\end{abstract}

\section{Introduction}
The associahedron is a classical object in combinatorics and discrete geometry that admits several equivalent combinatorial descriptions.
Its vertices can be interpreted as triangulations of a convex polygon, rooted binary trees, or full bracketings of a linearly ordered set, with edges corresponding to diagonal flips, tree rotations, or rebracketings, respectively (see, e.g.,~\cite{MR4639952}).
The graph of the associahedron has been studied extensively in the context of rotation distance~\cite{MR928904}, diameter~\cite{MR3197650}, shortest flip sequences~\cite{Dorfer2026}, chromatic number~\cite{MR5084652}, mixing time~\cite{MR4612926}, and combinatorial generation~\cite{MR1239499}.

\begin{figure}[t]
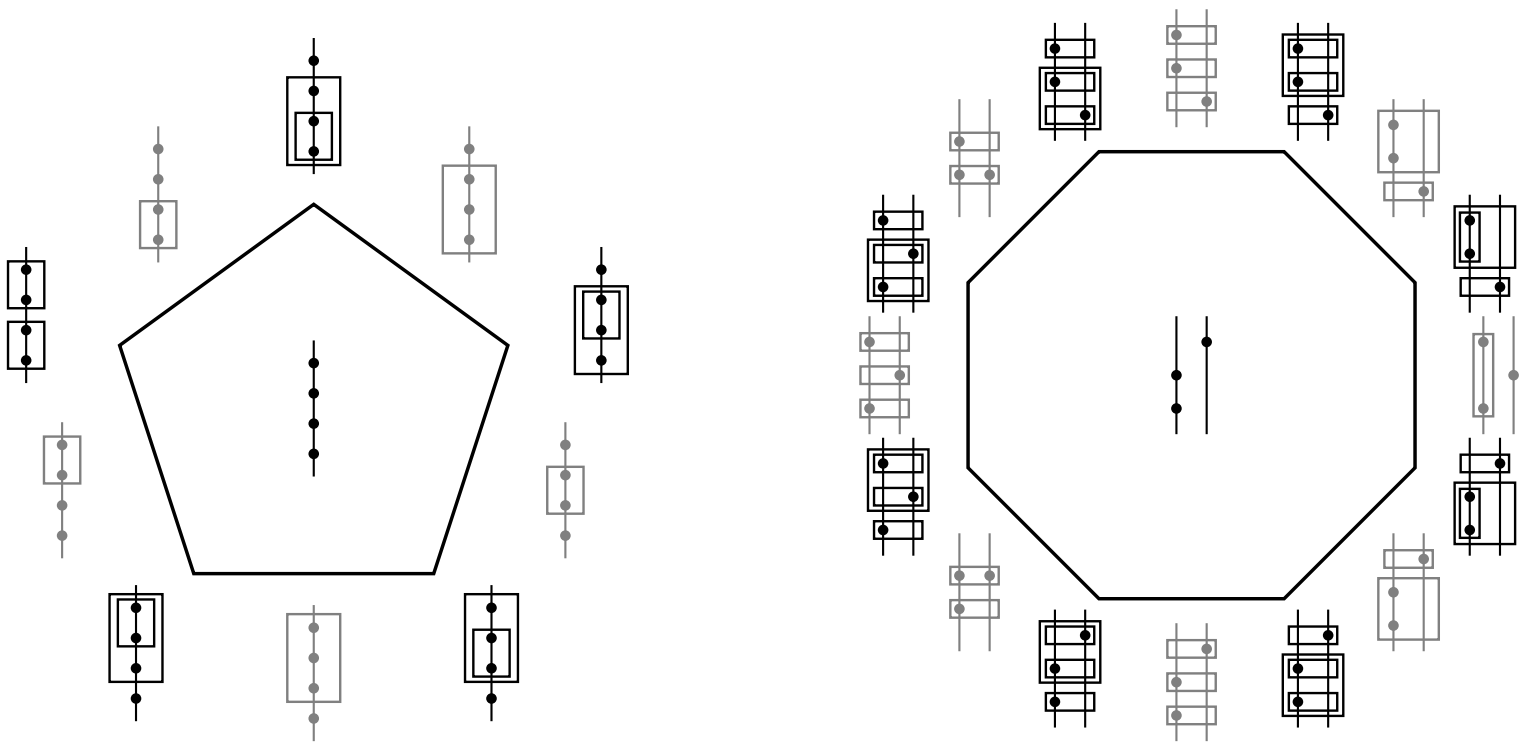

    \centering
    \figAssoc
    \hspace{4em}
    \figTwoAssoc
    \caption{The classical associahedron on four points (left) and the 2-associahedron on two lines containing two points and one point (right).
    Each face is illustrated by its corresponding (2-)bracketing, where boxes encode the groups of points and lines involved in collisions.
    We omit the box enclosing all points and those enclosing a single point and intersecting only its line.
    }
    \label{fig:assoc}
\end{figure}

A particularly useful way to view the associahedron is through the collisions of ordered points on a line.
Consider a sequence of distinct points on a line that are allowed to move towards one another while preserving their relative order.
Once a group of points collides, it can be regarded as a single object that may be subsequently collided with other groups of points.
This results in a hierarchy of collisions, which can equivalently be represented by a collection of nested brackets around the points.
The faces of the associahedron encode such collections, with the vertices corresponding to the maximal collections, and edges corresponding to the exchange of one single collision for another.
See \cref{fig:assoc}(left).

The 2-associahedra, introduced by Bottman~\cite{MR3924177} in the context of symplectic geometry, generalize this description from a single line to an arrangement of parallel lines, each containing a sequence of ordered points.
As before, points may move along their lines and collide with neighboring points, but now the lines themselves may also move and collide with neighboring lines.
When several consecutive lines collide, the points on these lines may remain distinct or collide in groups, while preserving their relative order on each original line.
The resulting line and groups of points can in turn participate in further collisions, giving rise to a richer hierarchy of collisions encoded by so-called 2-bracketings.
Analogously to the classical associahedron, the vertices of a 2-associahedron correspond to maximal 2-bracketings, with edges corresponding to exchanges of collisions.
See \cref{fig:assoc}(right).

Since their introduction, several structural properties of 2-associahedra have been established.
Bottman and Mavrides~\cite{MR5070738} showed that their completed face posets are Eulerian.
Backman, Bottman, and Poliakova~\cite{backman2024highercategoricalassociahedra} generalized the 2-associahedra to categorical $n$-associahedra and constructed complete polyhedral fan realizations for them.
More recently, the same authors obtained convex polytopal realizations of categorical $n$-associahedra~\cite{backman2026polytopalrealizationhighercategoricalassociahedra}.

\subparagraph{Hamiltonicity and combinatorial generation.}
The existence of Hamilton paths and cycles (i.e., spanning paths and cycles) in graphs of polytopes is a classical question in discrete geometry and has close connections to combinatorial generation.
We call a polytope Hamiltonian if its graph contains a Hamilton cycle.
When the vertices of a polytope encode combinatorial objects and its edges correspond to local modifications of these objects, a Hamilton path (or cycle) gives rise to a (cyclic) Gray code.
See the survey of M\"utze~\cite{MR4649606} for an overview.

Several general frameworks have been developed for constructing such Gray codes.
One particularly successful approach is the framework of Hartung, Hoang, M\"utze, and Williams~\cite{MR4391718}, based on so-called zigzag languages of permutations.
Although their framework is formulated in terms of permutations, the underlying recursive principle can be exploited more generally.

In this paper, we make use of this principle through the notion of a \defn{cylindrical projection}.
Such structures have appeared in earlier constructions of Hamilton cycles~\cite{MR1723053,MR2510231}, and were recently formalized in the setting of partially ordered sets by Poliakova~\cite{poliakova2026liftingcubicrealizationsweak}, whose terminology we adopt.
Roughly speaking, a cylindrical projection from a graph $G$ to a graph $H$ allows us to view $G$ as two copies of $H$ with a \emph{fiber path} connecting the two copies of each vertex of $H$.
Given a Hamilton path of $H$, we can obtain a Hamilton path of $G$ by traversing these fiber paths in alternating directions.

An obstacle arises, however, when we want to construct a Hamilton cycle rather than a Hamilton path.
If $H$ has a Hamilton cycle and an even number of vertices, then the two endpoints of the resulting Hamilton path of $G$ belong to the same copy of $H$ and are therefore adjacent.
If $H$ has an odd number of vertices, then the two endpoints belong to different copies of $H$, and hence we cannot in general close the path into a cycle.

\subparagraph{Our contributions.}
Our main result is the following.

\begin{restatable}{theorem}{mainthm}
\label{thm:main}
    Every 2-associahedron with at least three vertices is Hamiltonian.
\end{restatable}

As the multiplihedra are special cases of 2-associahedra~\cite{MR3924177}, our result implies the Hamiltonicity of their graphs whenever they have at least three vertices.
Our proof is constructive and yields a greedy algorithm for generating maximal 2-bracketings in cyclic Gray code order, without keeping track of previously generated bracketings (i.e., a \defn{history-free} algorithm).

To overcome the parity obstruction described above, we introduce \defn{phase-switching edges}.
They allow us to replace two consecutive fiber paths by a spanning path of their union whose endpoints belong to opposite copies of the smaller graph.
Beyond providing a common framework for the parity corrections used in several previous constructions, this notion complements the zigzag framework by providing a technique for lifting Hamilton cycles when the smaller graph has an odd number of vertices.
We expect this technique to be useful in establishing the Hamiltonicity of other families of combinatorial objects.

For 2-associahedra, we establish cylindrical projections by removing a topmost point or, in arrangements with at most three points, an empty outermost line.
We also derive a recurrence for their vertex counts and necessary conditions for these counts to be odd.

\subparagraph{Proof overview and outline.}
After introducing the necessary preliminaries in \cref{sec:prelims}, we establish sufficient conditions for lifting Hamilton cycles via cylindrical projections and phase-switching edges in \cref{sec:framework}.
As a first application of our framework, we revisit the Hamiltonicity of classical associahedra.
Unlike the previous construction of Hurtado and Noy~\cite{MR1723053}, which maintains a prescribed edge in the Hamilton cycle throughout the induction, our construction allows us to lift any Hamilton cycle of the smaller associahedron.

\begin{theorem}
\label{thm:assoc_cycle}
Every associahedron with at least three vertices is Hamiltonian.
\end{theorem}

In \cref{sec:proj}, we establish two types of cylindrical projections between the graphs of 2-associahedra, obtained by removing a topmost point or, under certain conditions, an empty outermost line.
In \cref{sec:count}, we identify the cases in which the parity obstruction may occur by counting the number of vertices modulo two.
Based on these results, we distinguish three cases in the proof of \cref{thm:main}.
For concentrated arrangements (i.e., exactly one line contains points), we identify suitable phase-switching edges in \cref{sec:concentrated}.

\begin{restatable}{theorem}{thmconcen}
\label{thm:concen_ham}
Every concentrated 2-associahedron with at least three vertices is Hamiltonian.
\end{restatable}

For non-concentrated arrangements (i.e., at least two lines contain points), the parity obstruction does not occur, allowing for a simpler construction in \cref{sec:noncon}.

\begin{restatable}{theorem}{thmnonconcen}
\label{thm:nonconcen_ham}
Every non-concentrated 2-associahedron with at least three vertices is Hamiltonian.
\end{restatable}

\begin{proof}[Proof of \cref{thm:main}]
    If the arrangement contains no points, we have a classical associahedron and use \cref{thm:assoc_cycle}.
    Otherwise, it follows from \cref{thm:concen_ham} and \cref{thm:nonconcen_ham}.
\end{proof}

Finally, in \cref{sec:algo}, we turn our construction into a greedy generation algorithm.

\section{Preliminaries}
\label{sec:prelims}
We denote by $[n]$ the set $\{1, \dots, n\}$.
For a fixed number $k$ of lines, we write $\mathbf 0=(0,\ldots,0)$ for the zero vector and $\mathbf e_a$ for the $a$th standard unit vector.
For a nonnegative integer $a$, we write $0^a$ for a sequence of $a$ zeros.

\subsection{Cylindrical projections and Hamiltonicity}
A graph is \defn{traceable} if it has a Hamilton path, and it is \defn{Hamiltonian} if it has a Hamilton cycle.
To construct Hamilton paths and cycles recursively, we use the following notion.

\begin{definition}
\label{def:cylindrical}
    Let $G$ and $H$ be two graphs, and $f: V(G) \to V(H)$ a mapping.
    We say that $f$ is a \defn{cylindrical projection} if
    \begin{enumerate}[label=\arabic*)]
        \item For each edge $uv$ of $G$, either $f(u) = f(v)$ or $f(u)f(v)$ is an edge of $H$;
        \item For every vertex $w\in V(H)$, the subgraph of $G$ induced by the fiber $f^{-1}(w)$ admits a spanning path $R_w$, which we call a \defn{fiber path} over $w$; and
        \item There are two sets $A$ and $B$, such that for each vertex $w \in V(H)$, the endpoints of $R_w$ are $a_w\in A$ and $b_w\in B$ (possibly with $a_w=b_w$), and the restrictions of $f$ to $A$ and $B$ induce graph isomorphisms $G[A] \cong H$ and $G[B] \cong H$.
    \end{enumerate}
\end{definition}

\begin{figure}[t]
    \centering
    \includegraphics[page=1,scale=0.8]{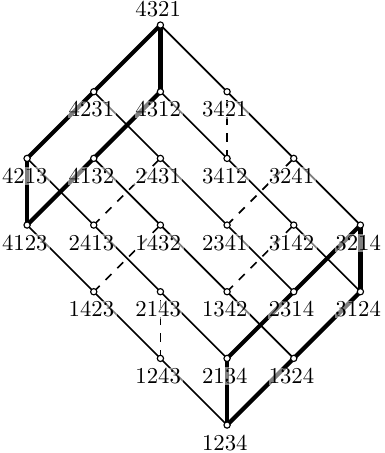}
    \caption{The cylindrical projection of the permutohedron on four elements onto that on three elements, obtained by deleting the element $4$.
    The two copies of the smaller graph are highlighted by bold edges, the fiber paths by thin solid edges, and the remaining edges by dashed edges.}
    \label{fig:perm}
\end{figure}

\begin{example}
Consider the graph of the permutohedron on $n$ elements, whose vertices are permutations of $\{1,\ldots,n\}$ and whose edges correspond to adjacent transpositions.
Deleting the largest element $n$ induces a cylindrical projection onto the graph of the permutohedron on $n-1$ elements.
Each fiber path is obtained by moving $n$ from the first to the last position, while keeping the relative order of the other elements unchanged.
The permutations starting with $n$ and those ending with $n$ induce the two copies of the smaller graph.
See \cref{fig:perm}.
\end{example}

\begin{figure}[t]
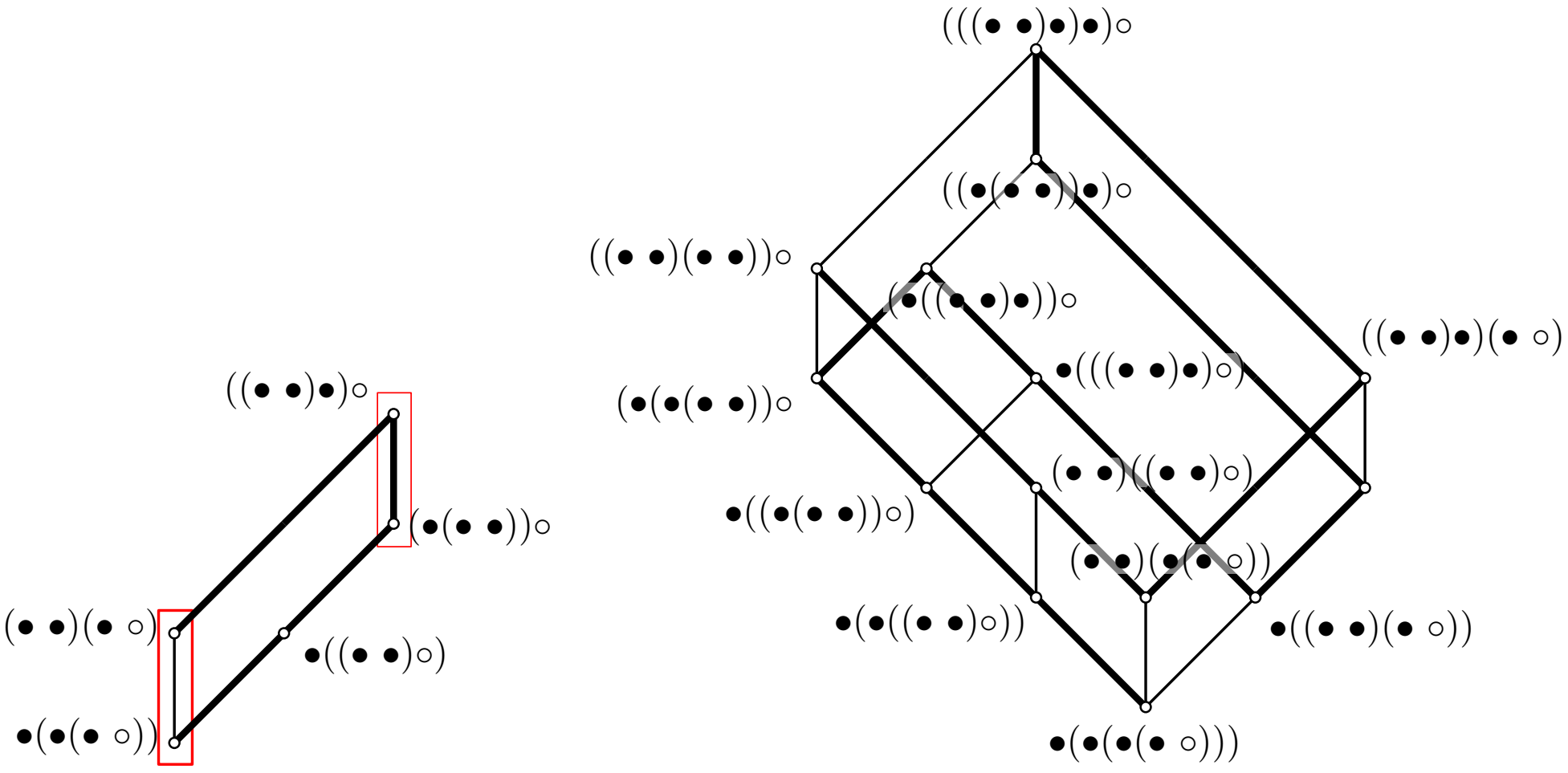

    \centering
    \includegraphics[page=2,scale=0.8]{perm}
    \hspace{0em}
    \includegraphics[page=3,scale=0.8]{perm}
    \caption{Illustration of the construction in \cref{prop:ham} for the cylindrical projections from $\cA_4$ to $\cA_3$ (left) and from $\cA_5$ to $\cA_4$ (right), obtained by deleting the rightmost point (the empty circle).
    The Hamilton paths obtained by traversing the fiber paths in alternating directions are highlighted by bold edges.
    On the left, the endpoints are adjacent, yielding a Hamilton cycle, whereas on the right, the endpoints belong to different copies of the smaller graph and are not adjacent.}
    \label{fig:proj_assoc}
\end{figure}

Cylindrical projections allow us to lift Hamilton paths and cycles from smaller graphs to larger ones.
The following lifting argument underlies the construction of Hurtado and Noy~\cite{MR1723053} and the zigzag framework of Hartung, Hoang, M\"{u}tze, and Williams~\cite{MR4391718}; see \cref{fig:proj_assoc}.

\begin{proposition}
\label{prop:ham}
    Let $G$ and $H$ be two graphs and $f: V(G) \to V(H)$ be a cylindrical projection.
    If $H$ is traceable, then $G$ is traceable.
    Further, if $H$ has an even number of vertices and is either Hamiltonian or an edge, and $|V(G)| \geq 3$, then $G$ is Hamiltonian.
\end{proposition}
\begin{proof}
    Let $R_w, A, B$ be defined as in \cref{def:cylindrical}.
    Let $v_1,\ldots,v_t$ be a Hamilton path of $H$.
    For $i\in[t]$, let $\overrightarrow{R}_i$ denote the fiber path over $v_i$ from $a_{v_i}$ to $b_{v_i}$, and let $\overleftarrow{R}_i$ denote its reverse.
	Then it is easy to see that the concatenation of $\overleftarrow{R}_1, \overrightarrow{R}_2, \overleftarrow{R}_3, \overrightarrow{R}_4, \dots$ forms a Hamilton path $P$ of $G$.
    Further, if $v_tv_1$ is an edge of $H$, and $H$ has an even number of vertices, then the first and last vertices in $P$ are also adjacent in $G$, certifying that $G$ is Hamiltonian.
\end{proof}

\subsection{Classical associahedra}
Consider $n$ ordered points $p_1,\ldots,p_n$ on a line.
For $1\leq i\leq j\leq n$, we write
$[i,j]=\{p_i,\ldots,p_j\}$.
A \defn{bracket} is a nonempty interval $[i,j]$.
Two brackets are \defn{compatible} if they are disjoint or one contains the other.
A \defn{bracketing} is a collection of pairwise compatible brackets.
The singleton brackets and the bracket $[1,n]$ are called \defn{trivial brackets}.
Let $\mathcal{A}_n$ denote the graph whose vertices are inclusion-maximal bracketings and whose edges correspond to exchanges of a single nontrivial bracket.
We recall the following well-known fact (see, e.g.,~\cite{MR1723053}).

\begin{lemma}
\label{lem:binary-tree-parity}
The number of vertices of $\mathcal{A}_n$ is the $(n-1)$th Catalan number, i.e.,
\[
    |V(\cA_n)| = \Cat_{n-1}
        = \frac{1}{n}\binom{2n-2}{n-1}.
\]
Moreover, $|V(\cA_n)|$ is odd if and only if
$n$ is a power of two.
\end{lemma}

\subsection{2-associahedra}
Let $\mathbf{m}=(m_1,\ldots,m_k)$ be a vector of nonnegative integers.
Consider a collection $\cL=\{\ell_1,\ldots,\ell_k\}$ of vertical lines, ordered from left to right, where each line $\ell_i$ contains $m_i$ points $p_{i,1},\ldots,p_{i,m_i}$, ordered from bottom to top.
We denote the collection of all points by $\cP$.
We refer to such a configuration of points and lines as an \defn{($\vect{m}$-)arrangement}.
An arrangement with \emph{at least one point} is called \emph{concentrated} if exactly one line contains points, and \emph{non-concentrated} otherwise.

A \defn{block} is a pair $(L,P)$, where $L$ is a nonempty set of consecutive lines and $P$ is a set of points on these lines such that, on each line in $L$, the points of $P$ form a (possibly empty) consecutive sequence.
(Blocks with nonempty point sets are called \emph{2-brackets} by Bottman~\cite{MR3924177}.)
We say that a block $(L,P)$ is \defn{contained} in a block $(L',P')$ if $L\subseteq L'$ and $P\subseteq P'$.
Two blocks are \defn{nested} if one is contained in the other.
A block is \defn{trivial} if it is of the form $(\{\ell_i\},\emptyset)$ with $m_i=0$, $(\{\ell_i\},\{p_{i,j}\})$, or $(\cL,\cP)$.

We distinguish two types of collisions:
\begin{itemize}
    \item A \defn{point collision} consists of a single block $(L,P)$ with $|L|=1$, where $P\neq\emptyset$.

    \item A \defn{line collision} consists of a collection of blocks $(L,P_1),\ldots,(L,P_t)$ with $|L|\geq 2$, where $P_1,\ldots,P_t$ partition the points on the lines in $L$.
    If these lines contain no points, the collision consists of the single block $(L,\emptyset)$.
\end{itemize}

Each collision $C$ is equipped with a total order $\prec_C$ on its blocks, called its \defn{height order}, which respects the order of the points on each line.
For a collision $C$, define a strict partial order $\triangleleft_C$ on $\mathcal P$ by declaring that $p\triangleleft_C p'$ if and only if $p$ lies below $p'$ on the same line or $p\in P$, $p'\in P'$, and $(L,P)\prec_C(L,P')$.
Two collisions $C$ and $C'$ are \defn{compatible} if
\begin{enumerate}
    \item their sets of lines are disjoint or nested;
    \item any two blocks in $C$ and $C'$ are nested or have disjoint point sets;
    \item the partial orders $\triangleleft_C$ and $\triangleleft_{C'}$ admit a common linear extension.
\end{enumerate}

A \defn{2-bracketing} is the union of a collection of pairwise compatible collisions and the set of all trivial blocks, together with the height orders inherited from the collisions.
A \defn{coarsening} of a 2-bracketing $B$ is a 2-bracketing obtained by removing some blocks of $B$ and retaining the height orders on the remaining blocks.
A proper coarsening is \defn{immediate} if there is no intermediate 2-bracketing.

A \defn{flip} replaces a maximal 2-bracketing by a distinct maximal 2-bracketing with which it shares a common immediate coarsening.
Let $\cA_{\vect{m}}$ denote the graph of the 2-associahedron associated with $\vect{m}$.
Its vertices are maximal 2-bracketings, and its edges correspond to all the flips.
Note that $\cA_{(n)}$ is precisely the classical associahedron $\cA_n$ and that, extending Bottman's definition to arrangements without points, we have $\cA_{\mathbf 0}=\cA_k$.

\subsection{Tree representation}
It will be useful to represent maximal 2-bracketings by two rooted trees, one describing the collisions of lines and the other describing the collisions of points.

Let $B$ be a maximal 2-bracketing, and let $T_B$ and $S_B$ be the two rooted trees associated with $B$, defined as follows.
We drop the subscripts $B$ when it is clear from context.

The nodes of $T$ are precisely the sets of lines appearing in $B$.
The root of $T$ is $\cL$, and the parent of each non-root node is its smallest strict superset among these sets.
Hence, its leaves are the singleton sets of lines.
The label of each node is the set of lines corresponding to its descendant leaves.

\begin{figure}[t]
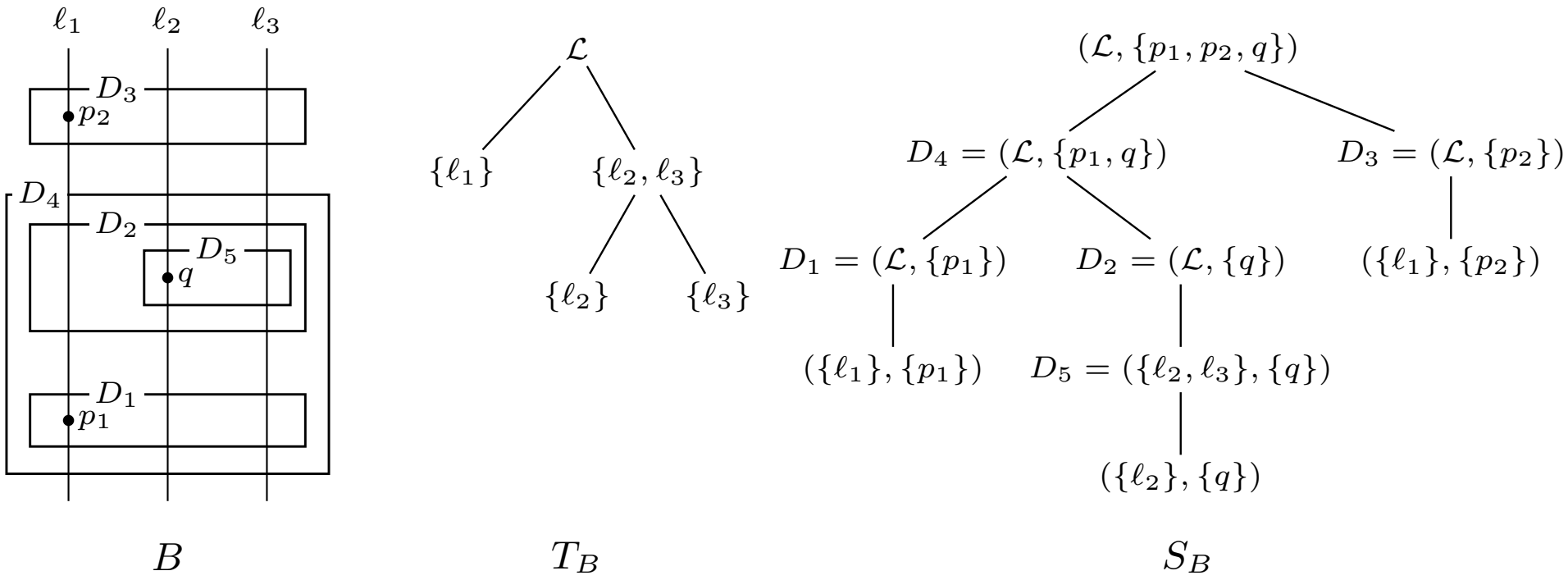

    \centering
    \figTreeRep
    \caption{A maximal 2-bracketing $B$ (left) and its corresponding trees $T_B$ (middle) and $S_B$ (right).
    }
    \label{fig:tree_rep}
\end{figure}

The nodes of $S$ are the blocks of $B$ with nonempty point sets.
If $\cP\neq\emptyset$, the root of $S$ is $(\cL,\cP)$, and the parent of each non-root block is the smallest block of $B$ properly containing it.
Hence, its leaves are the singleton blocks corresponding to individual points.
The set of lines of each node of $S$ is a node of $T$, and its point set consists precisely of the points corresponding to its descendant leaves.
If $\cP=\emptyset$, then $S$ is empty.
See \cref{fig:tree_rep} for an example of a maximal 2-bracketing and its trees.

As stated in \cref{lem:tree_characterization} below, every node of $S$ has at most two children, and whenever a node has two children, their corresponding blocks have the same set of lines and disjoint sets of points.
We order these two children according to their height order in $B$, taking the lower block as the first child and the upper block as the second child.
By drawing the first child on the left and the second child on the right, we obtain a left-to-right order on the leaves of $S$.

The following characterization of maximal 2-bracketings follows from Bottman's dimension formula and his correspondence between stable tree pairs and 2-bracketings~\cite{MR3924177}.

\begin{lemma}{\cite[Lemma~3.5 and Theorem~3.17]{MR3924177}}
\label{lem:tree_characterization}
    Let $T$ and $S$ be trees with the node labels, roots, and leaves described above, where the children of each node of $S$ are ordered (and $S$ is empty if $\cP=\emptyset$).
    Then $T$ and $S$ represent a unique maximal 2-bracketing if and only if the following properties hold:
    \begin{enumerate}[label=(\arabic*),ref=\arabic*]
        \item \label{prop:tree_binary}
        Every internal node of $T$ has exactly two children.

        \item \label{prop:block_children}
        Every internal node $(L,P)$ of $S$ has either two children whose sets of lines are both $L$, or exactly one child whose set of lines is a child of $L$ in $T$.

        \item \label{prop:leaf_order}
        For any two points on the same line, the leaf corresponding to the lower point precedes the leaf corresponding to the higher point in the left-to-right leaf order of $S$.
    \end{enumerate}
\end{lemma}

For completeness, we give a short proof of this characterization, assuming familiarity with Bottman's stable tree pairs.

\begin{proof}
Suppose first that $\mathcal P\neq\emptyset$.
By Bottman's dimension formula~\cite[Lemma~3.5(a)]{MR3924177}, the seam tree $T_s$ of a zero-dimensional stable tree pair is binary.
Moreover, by the dimension formula and the coherence conditions, every component vertex of the bubble tree $T_b$ has either one incoming solid edge whose source has two incoming dashed edges, or two incoming solid edges whose sources have exactly one incoming dashed edge in total.
Contracting all solid edges of $T_b$ therefore yields a tree $S$ whose internal nodes have either one or two children, while the seam tree $T_s$ gives $T$.
The line-set and point-set labels of the nodes of $S$ are determined by the coherence map and the descendant marked vertices, respectively, as in~\cite[Definition~3.18]{MR3924177}.
Property~2 follows from the coherence conditions, and Property~3 follows from the order of the marked vertices.

Conversely, given trees $T$ and $S$ satisfying Properties~1--3, we reconstruct a zero-dimensional stable tree pair by setting $T_s=T$ and replacing the edges of $S$ by dashed edges.
For each binary node of $S$, we introduce one incoming solid edge and attach both incoming dashed edges to its source in their prescribed order.
For each unary node $(L,P)$ of $S$, we introduce two incoming solid edges, ordered according to the two children of $L$ in $T$, and attach the incoming dashed edge to the source corresponding to the line set of its child.
The coherence map is determined by the line-set labels and the above construction.
The resulting tree pair satisfies Bottman's stability and coherence conditions, and all summands in his dimension formula vanish.
These constructions are mutually inverse, establishing the correspondence with Bottman's zero-dimensional stable tree pairs~\cite{MR3924177}.

If $\mathcal P=\emptyset$, the characterization reduces to that of maximal bracketings of the lines.
\end{proof}

\subsection{Flips between maximal 2-bracketings}
\begin{figure}[t]
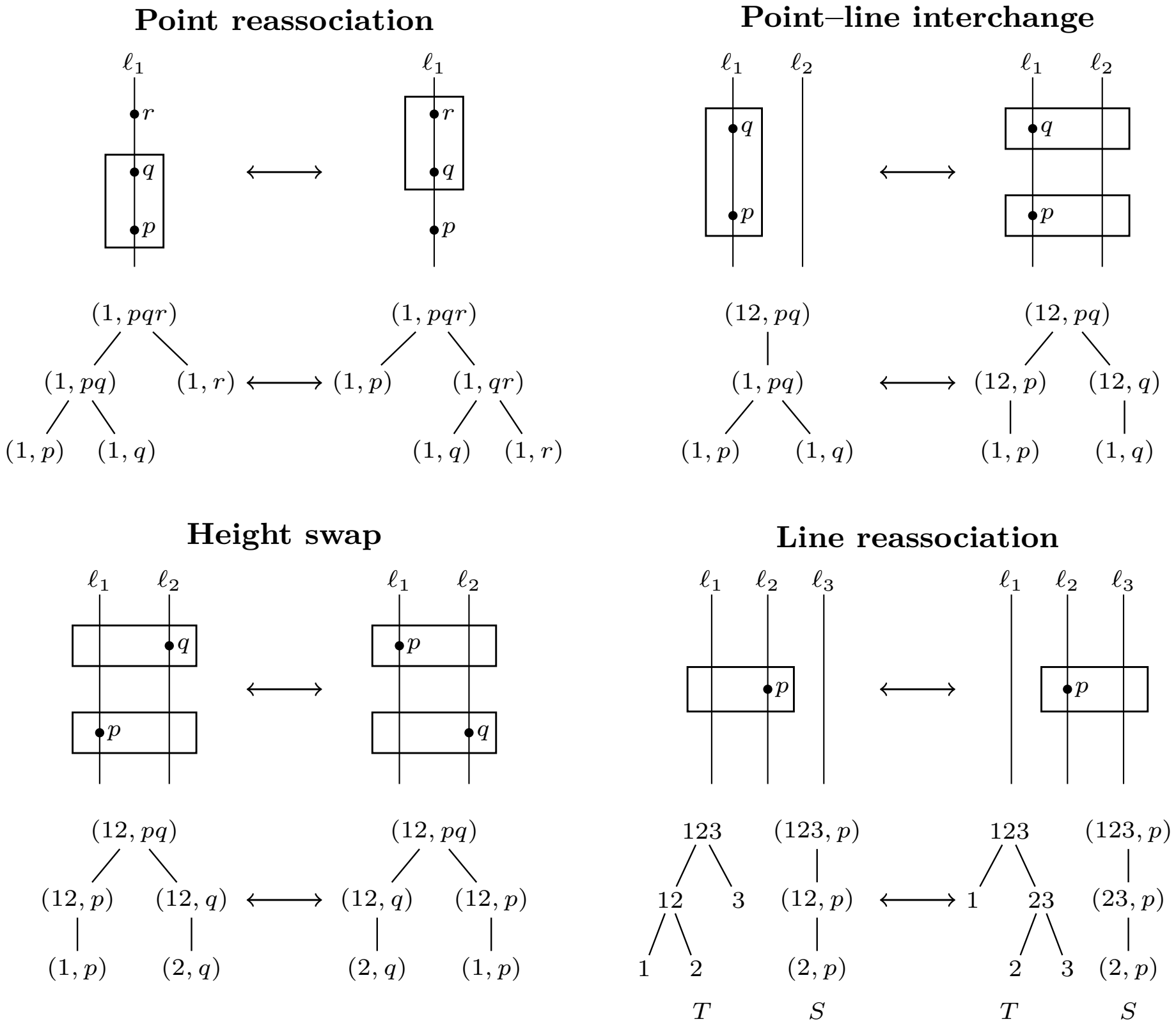

    \centering
    \figFourFlips
    \caption{The four types of flips between maximal 2-bracketings, together with the corresponding modifications of their trees.
    For brevity, a block label $(12,pq)$ denotes $(\{\ell_1,\ell_2\},\{p,q\})$, and similarly for the other labels.
    The tree $T$ remains unchanged in the first three types and is therefore omitted.}
    \label{fig:flips}
\end{figure}

Using the tree representation above, we can characterize all flips in terms of local modifications of the trees $T$ and $S$.
We distinguish four types of flips, described below~\cite[proof of Proposition~4.6]{MR3924177}; see \cref{fig:flips} for an illustration.
In each case, the parts of $T$ and $S$ not mentioned remain unchanged.

\begin{description}
    \item[Point reassociation.]
    This type of flip changes which two of three groups of points on the same set of lines collide first, analogously to a flip in the classical associahedron.

    More precisely, consider a node $D$ of $S$ with two children, one of which has first child $D_1$ and second child $D_2$, while the other is $D_3$.
    If $D_3$ is the second child of $D$, the flip replaces the local tree structure $((D_1,D_2),D_3)$ by $(D_1,(D_2,D_3))$.
    If $D_3$ is the first child of $D$, the flip replaces $(D_3,(D_1,D_2))$ by $((D_3,D_1),D_2)$.
    In other words, we perform a tree rotation in $S$.

    \item[Point--line interchange.]
    This type of flip changes whether two groups of points collide before or after their set of lines collides with another set of lines.

    Consider a node $L$ of $T$ with children $L_1$ and $L_2$, and a node $D=(L,P)$ of $S$.
    Suppose $D$ has a single child $(L_i,P)$, which in turn has first child $(L_i,P_1)$ and second child $(L_i,P_2)$, for some $i\in\{1,2\}$.
    The flip replaces $(L_i,P)$ by two children $(L,P_1)$ and $(L,P_2)$ of $D$, having $(L_i,P_1)$ and $(L_i,P_2)$ as their respective single children.
    The order of the two groups of points is preserved.

    Conversely, if $D$ has first child $(L,P_1)$ and second child $(L,P_2)$ whose single children are $(L_i,P_1)$ and $(L_i,P_2)$, respectively, the flip replaces the two children of $D$ by a single child $(L_i,P)$ having $(L_i,P_1)$ and $(L_i,P_2)$ as its first and second children, respectively.

    \item[Height swap.]
    This type of flip exchanges the relative height order of two groups of points when their sets of lines collide.

    Consider a node $L$ of $T$ with children $L_1$ and $L_2$, and a node $D=(L,P)$ of $S$.
    Suppose $D$ has two children $(L,P_1)$ and $(L,P_2)$ whose single children have different sets of lines $L_1$ and $L_2$.
    The flip exchanges the first and second children of $D$, together with their subtrees.

    \item[Line reassociation.]
    This type of flip changes which two of three consecutive sets of lines collide first, provided that no groups of points merge during the intermediate line collision.

    Consider a node $L$ of $T$ with two children, one of which is an internal node $M$.
    Let $L_1,L_2,L_3$ be the two children of $M$ and the other child of $L$, indexed according to their left-to-right order in the arrangement.
    Thus, $M$ is either $L_1\cup L_2$ or $L_2\cup L_3$.
    Let $M'$ denote the other of these two sets.

    This flip is possible if every node of $S$ whose set of lines is $M$ has exactly one child.
    We perform a tree rotation in $T$ by replacing $M$ with $M'$.

    In $S$, we first remove every node whose set of lines is $M$, connecting its parent directly to its single child.
    Then, for every edge joining a node $(L,P)$ to its child $(L_j,P)$ with $L_j\subseteq M'$, we subdivide this edge by introducing the node $(M',P)$.
\end{description}

\section{Lifting Hamilton cycles via phase-switching edges}
\label{sec:framework}
\begin{figure}[t]
    \centering
    \includegraphics[page=5,width=\textwidth]{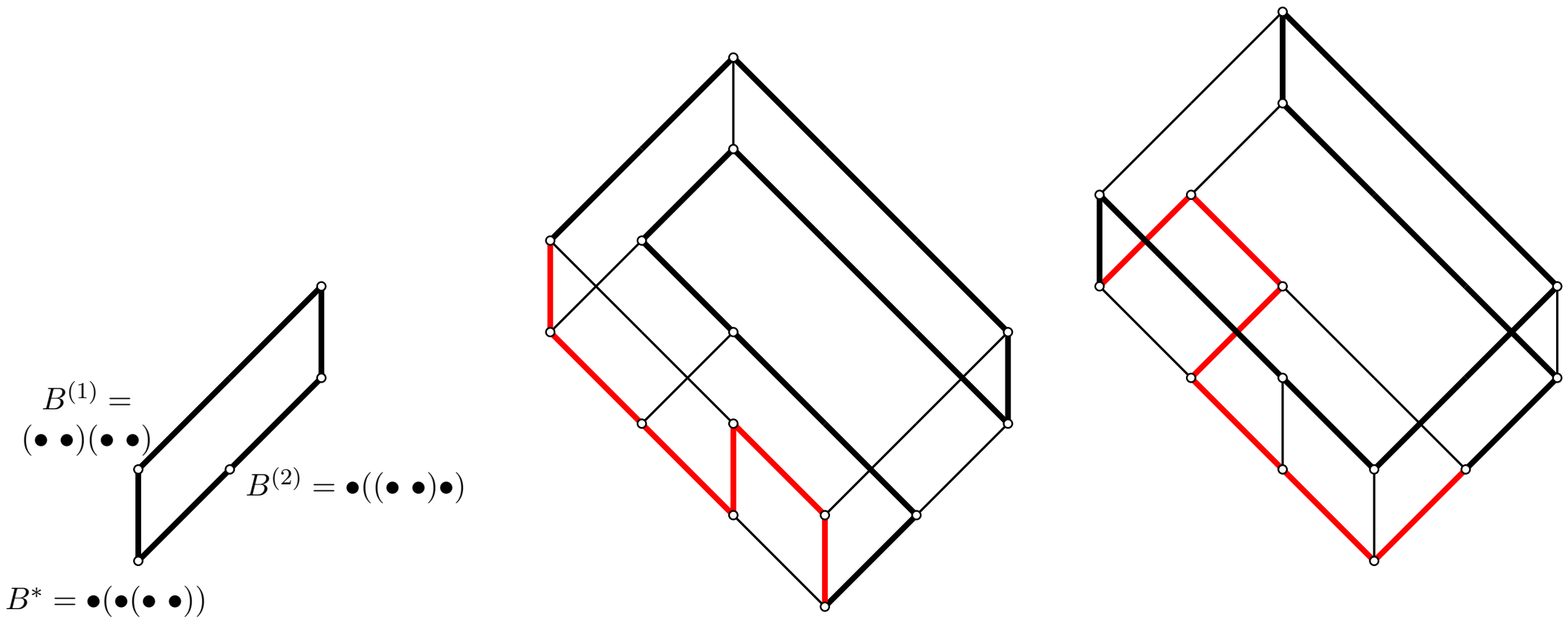}
    \caption{Both edges incident to $B^\star$ in $\cA_4$ (left) are phase-switching.
    Replacing the ordinary traversal of the corresponding fibers by the red spanning paths yields Hamilton cycles of $\cA_5$ (middle and right).
    The right panel resolves the parity obstruction illustrated in \cref{fig:proj_assoc} (right).}
    \label{fig:savior}
\end{figure}

The construction in \cref{prop:ham} relies on the parity of the number of vertices of the smaller graph.
When this number is odd, it produces a Hamilton path whose endpoints lie in different copies of the smaller graph, preventing us from closing the path into a Hamilton cycle; see \cref{fig:proj_assoc}(right).
To overcome this obstruction, we aim to modify the construction so that both endpoints of the resulting Hamilton path lie in the same copy of the smaller graph.
It turns out that this can be achieved by suitably modifying the traversal of just two consecutive fibers; see \cref{fig:savior}.
We formalize this idea through the notion of a phase-switching edge.
Variants of this idea have appeared implicitly in constructions of Hamilton cycles in flip graphs of triangulations and polygon dissections~\cite{MR1723053, MR2510231, MR4908409}.
Here, we formalize this idea in the more general setting of cylindrical projections.

\begin{definition}
    Let $G, H$ be two graphs and $f: V(G) \to V(H)$ be a cylindrical projection.
    For an edge $uv$ of $H$, let $R_u$ and $R_v$ be the fiber paths over $u$ and $v$, respectively.
    Let \defn{ladder} $L_f(uv)$ be the subgraph of $G$ induced by $f^{-1}(\{u,v\})$ (i.e., it is the induced subgraph on vertices of $R_u$ and $R_v$).
    The edge $uv$ is a \emph{phase-switching edge} if $L_f(uv)$ contains a spanning path from $a_u$ to $b_v$ or from $b_u$ to $a_v$.
\end{definition}

\begin{lemma}
\label{lem:savior}
    Let $G, H$ be two graphs and $f: V(G) \to V(H)$ be a cylindrical projection.
    Suppose that $H$ admits a Hamilton cycle that has odd length and contains a phase-switching edge.
    Then $G$ also has a Hamilton cycle.
\end{lemma}
\begin{proof}
    We modify the proof of \cref{prop:ham}.
    In particular, since $H$ has a Hamilton cycle, we can assume that $v_1v_2$ is the phase-switching edge.
    Let $Q$ be the spanning path of the ladder $L_f(v_1v_2)$.
    Assume, by exchanging $A$ and $B$ if necessary, that $Q$ starts in $A$.
    Then with the observation that $t$ is odd, the concatenation of $Q, \overleftarrow{R}_3, \overrightarrow{R}_4, \overleftarrow{R}_5, \dots, \overleftarrow{R}_t$ forms a Hamilton path of $G$.
    Further, the endpoints of this path are the copies of $v_1$ and $v_t$ in $A$.
    Since $v_1v_t$ is an edge of the Hamilton cycle of $H$, it follows that the constructed Hamilton path above is also a Hamilton cycle.
\end{proof}

A \defn{square ladder} consists of two vertex-disjoint paths on $k$ vertices each, called \defn{rails}, together with edges joining their corresponding vertices, called \defn{rungs}.
An \defn{almost-square ladder} is obtained from a square ladder by subdividing exactly one edge of either rail.
A square or almost-square ladder is \defn{odd} if it has an odd number of rungs.
Then the following lemma is immediate from the definitions.

\begin{figure}[t]
    \centering
    \includegraphics{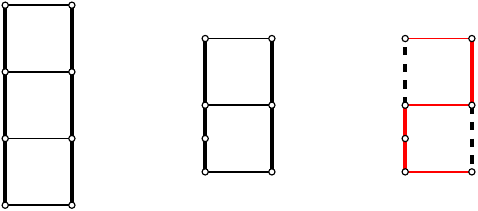}
    \caption{A square ladder (left) and an almost-square ladder (middle). The bold paths are the rails, and the thin edges are the rungs. The middle ladder is odd, and the solid path (right) traces a spanning path that satisfies the condition for a phase-switching edge.}
    \label{fig:ladder}
\end{figure}

\begin{lemma}
    \label{cor:basic_savior}
    Suppose the ladder of an edge $uv$ contains an odd square ladder or an odd almost-square ladder as a spanning subgraph, whose rails are $R_u$ and $R_v$.
    Then $uv$ is a phase-switching edge.
\end{lemma}

\subsection{Hamiltonicity of the classical associahedra}
As a demonstration of \cref{lem:savior}, we revisit the Hamiltonicity of classical associahedra, first established by Lucas~\cite{MR920505}.
Our proof is closely related to that of Hurtado and Noy~\cite{MR1723053}.
However, instead of maintaining a prescribed edge in the recursively constructed Hamilton cycle, we identify a vertex all of whose incident edges are phase-switching whenever the parity obstruction occurs.
Consequently, in our construction, any Hamilton cycle of the smaller associahedron can be lifted.

\begin{theoremrestatement}{thm:assoc_cycle}
    Every associahedron $\cA_n$ has a Hamilton cycle, for $n\geq4$.
\end{theoremrestatement}
\begin{proof}
    We prove the theorem by induction.
    For the base case, $\mathcal{A}_4$ is a 5-cycle and hence has a Hamilton cycle.
    For the inductive step, consider the mapping $f: \mathcal{A}_{n+1} \to \mathcal{A}_n$ obtained by removing the last point $p_{n+1}$ from every bracket, keeping only one copy of each resulting bracket, and removing empty brackets.
    That $f$ is a cylindrical projection follows from \cite[Lemma~3.1]{MR1723053}, where the corresponding map is described in terms of polygon triangulations.
    If $|V(\mathcal{A}_n)|$ is even, then by \cref{prop:ham}, we can lift the Hamiltonicity of $\mathcal{A}_n$ to $\mathcal{A}_{n+1}$.
    Otherwise, $|V(\mathcal{A}_n)|$ is odd.
    By \cref{lem:binary-tree-parity}, $n$ must be a power of two.

    Consider the bracketing
    $B^\star := \bigl\{[j,n]:1\le j\le n-1\bigr\}$,
    where we omit singleton brackets throughout the proof.
    That is, the non-singleton brackets of $B^\star$ are precisely the intervals of size at least two containing the last point $p_n$.
    The $n-2$ neighbors of $B^\star$ are naturally indexed by $i\in[n-2]$, as follows.
    Let $B^{(i)}$ be obtained from $B^\star$ by the flip $[i+1,n]\longleftrightarrow[i,i+1]$.
    See \cref{fig:savior} for an illustration.

    \begin{claim}
    \label{claim:assoc_savior_edge}
        For $i\in\{1, \dots, n-2\}$, $B^\star B^{(i)}$ is a phase-switching edge.
    \end{claim}

    \begin{claimproof}
        Consider the fiber path $R$ for $B^\star$ in the cylindrical projection $f\colon V(\cA_{n+1})\to V(\cA_n)$.
        Note that each lift of a maximal bracketing is obtained by choosing a bracket containing $p_n$, adding $p_{n+1}$ to all its strict supersets, and introducing a new bracket consisting of the chosen bracket together with $p_{n+1}$.

        Hence, $R=(v_1,\dots,v_n)$, where for $t\in\{1, \dots, n\}$, $v_t$ is the following bracketing:
        \[
            v_t =
            \bigl\{[j,n]:t\le j\le n-1\bigr\}
            \cup
            \bigl\{[j,n+1]:1\le j\le t\bigr\}.
        \]

        Further, the fiber path $R'$ for $B^{(i)}$ is $(u_1,\dots,u_i,u_{i+2},\dots,u_n)$, where for $t\in[n]\setminus\{i+1\}$,
        \[
            u_t =
            \Bigl(
                v_t\setminus
                \bigl\{[i+1,n],[i+1,n+1]\bigr\}
            \Bigr)
            \cup\bigl\{[i,i+1]\bigr\}.
        \]

        It is then easy to see that $u_tv_t$ is an edge of $\cA_{n+1}$ for every $t\in[n]\setminus\{i+1\}$.
        Together with the fiber paths $R$ and $R'$, these edges form a spanning almost-square ladder of $L_f(B^\star B^{(i)})$ with $n-1$ rungs.
        Since $n$ is even, this ladder is odd, and hence $B^\star B^{(i)}$ is a phase-switching edge.
    \end{claimproof}

    Since every edge incident to $B^\star$ is a
    phase-switching edge, every Hamilton cycle of $\cA_n$
    contains a phase-switching edge.
    Hence, by \cref{lem:savior}, $\cA_{n+1}$ has a
    Hamilton cycle.
\end{proof}

\section{Cylindrical projections of 2-associahedra}
\label{sec:proj}

In this section, we establish two types of cylindrical projections between the graphs of 2-associahedra.
The first is obtained by removing the topmost point on any line, and the second by removing an empty outermost line from an arrangement with at most three points.

\subsection{Removing a point}
We now show that removing the topmost point on any line induces a cylindrical projection between the corresponding 2-associahedron graphs.
By repeatedly removing such points, we obtain a tower of cylindrical projections
$ \cA_{\mathbf m^{(0)}} \to \cA_{\mathbf m^{(1)}} \to \cdots \to \cA_{\mathbf 0}, $
where $\mathbf m^{(0)}=\mathbf m$.
The final projection, obtained by removing the sole remaining point, is an isomorphism onto the classical associahedron $\cA_k$.

Let $\mathbf m=(m_1,\ldots,m_k)\neq\mathbf 0$, and fix any $a\in\{1,\ldots,k\}$ with $m_a>0$.
Let $b=m_a$, let $p=p_{a,b}$ be the topmost point on $\ell_a$, and let $\overline{\mathbf m}=\mathbf m-\mathbf e_a$.

For a 2-bracketing $B$ of the arrangement associated with $\mathbf m$, the \defn{restriction} of $B$ to $\overline{\mathbf m}$ is obtained by removing $p$ from every block, discarding blocks with empty point sets, and keeping only one copy of each identical block.
Every line set appearing in $B$ that contains no remaining points is represented by its empty block.
The remaining blocks inherit their height orders from $B$.
As we show below, the restriction of a maximal 2-bracketing is again maximal.
We denote the resulting map by $\pi\colon V(\cA_{\mathbf m})\to V(\cA_{\overline{\mathbf m}})$.

\begin{lemma}
\label{lem:proj}
    The map $\pi$ is a cylindrical projection.
\end{lemma}

Before giving the formal proof, we briefly describe its general idea.
Consider a maximal 2-bracketing $\bar B$ of the arrangement obtained by removing $p$.
Imagine representing its blocks by nested regions in the plane, where each region intersects exactly the lines and contains exactly the points of the corresponding block.
To obtain all the lifts of $\bar B$, we reinsert $p$ on $\ell_a$.
We first reinsert $p$ as low as possible (and still higher than all other points of $\ell_a$), and then move $p$ upwards.
As $p$ moves across the boundaries of the regions, the possible bracketings involving $p$ change.
The key observation is that the resulting lifts can be ordered along this movement so that consecutive lifts differ by a single flip.
This ordering gives us the desired fiber path.
The two endpoints of this path correspond to inserting $p$ at its lowest and highest possible positions.
These two ways of inserting $p$ preserve the adjacencies between maximal 2-bracketings of the smaller arrangement, giving rise to two copies of $\cA_{\overline{\mathbf m}}$.

To formalize this construction, we use the tree representation of 2-bracketings introduced by Bottman~\cite{MR3924177}, which allows us to characterize the flips between maximal 2-bracketings.

\begin{figure}[t]
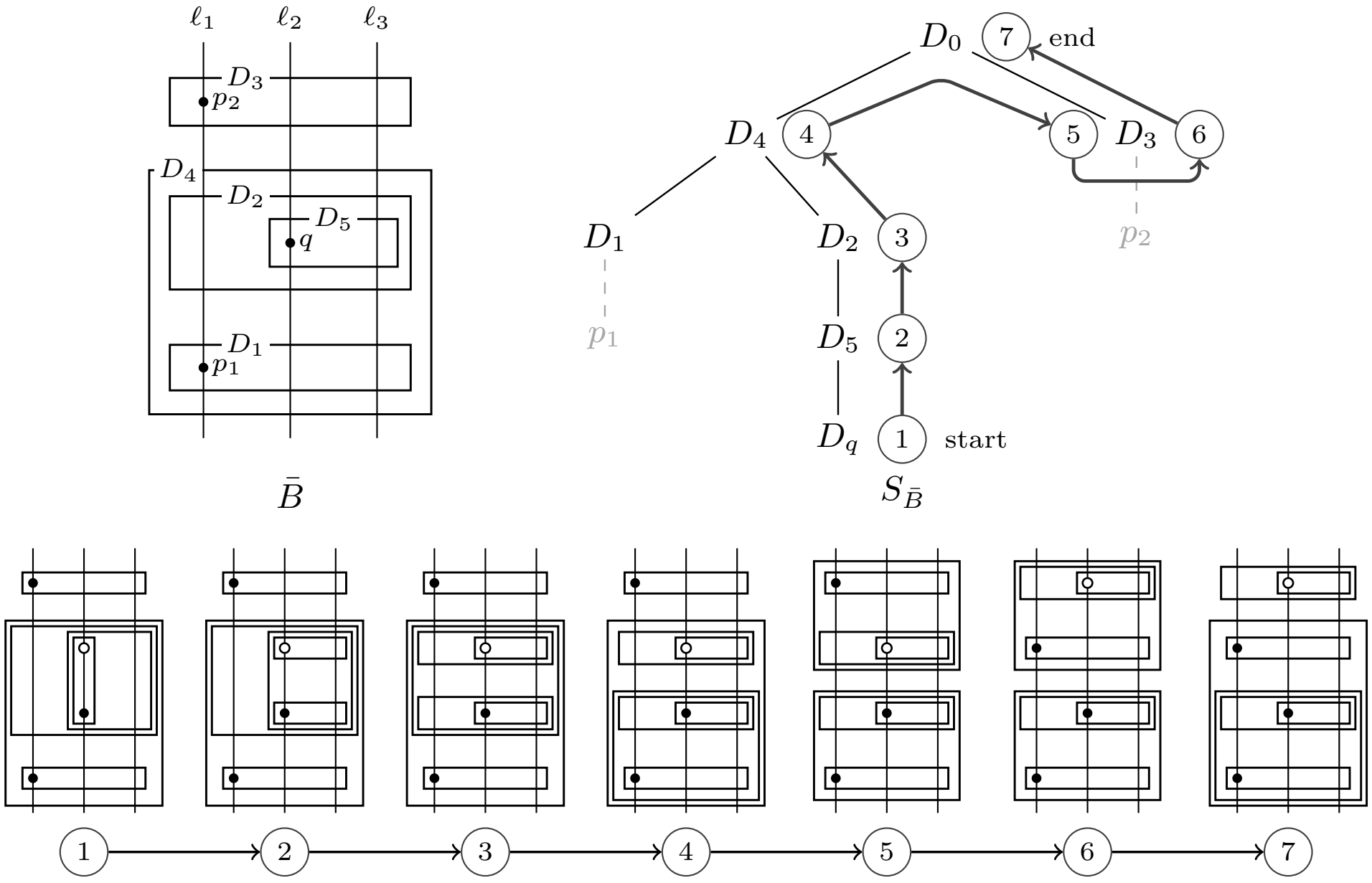

    \centering
    \figProjWalk
    \par\medskip
    \figProjFiber
    \caption{The construction of a fiber path by inserting a new point ($\circ$) above $q$ on $\ell_2$.
    The nodes and edges of $S_{\bar B}$ not belonging to $S[a]$ are shown in gray.
    The numbered positions along the boundary walk correspond to the seven lifts shown below.}
    \label{fig:proj}
\end{figure}

\begin{proof}[Proof of \cref{lem:proj}]
We use the tree representation of maximal 2-bracketings to analyze the restriction map $\pi$ and its fibers.
Removing $p$ leaves the tree $T_B$ unchanged, but modifies the tree $S_B$.
More precisely, we remove $p$ from the point set of every block of $S_B$, discard blocks with empty point sets, and identify identical blocks.

We now establish the three conditions of \cref{def:cylindrical} in three separate claims.

\begin{claim}
\label{claim:proj_edge}
    The restriction of a maximal 2-bracketing is again maximal.
    Moreover, for every edge $BB'$ of $\cA_{\mathbf m}$, the restrictions $\pi(B)$ and $\pi(B')$ are either equal or adjacent in $\cA_{\overline{\mathbf m}}$.
\end{claim}
\begin{claimproof}
    Let $B$ be a maximal 2-bracketing, and let $T$ and $S$ be its corresponding trees.
    Recall that removing $p$ leaves $T$ unchanged.
    If $p$ is the only point in the arrangement, we simply discard $S$.
    Otherwise, let $D$ be the first node with two children on the path from the leaf corresponding to $p$ to the root of $S$.
    Removing $p$ eliminates all nodes on this path strictly below $D$, since their point sets consist only of $p$.
    The node $D$ now has a single child with the same set of lines, so we identify $D$ with this child.
    Finally, we remove $p$ from the point sets of all remaining nodes.
    Since $T$ is unchanged, Property~\ref{prop:tree_binary} of \cref{lem:tree_characterization} still holds.
    The remaining nodes of $S$ still have the types of children specified in Property~\ref{prop:block_children}, and the leaf order is obtained from the original leaf order by deleting $p$, so Property~\ref{prop:leaf_order} also holds.
    Hence, by \cref{lem:tree_characterization}, the restriction of $B$ is maximal.

    Now consider a flip between two maximal 2-bracketings $B$ and $B'$.
    For a point reassociation, a point--line interchange, or a height swap, if all groups of points involved in the flip remain nonempty after removing $p$, the same flip relates the restrictions of $B$ and $B'$.
    Otherwise, one of these groups disappears and the two local tree structures become identical after restriction.
    For a line reassociation, removing $p$ leaves the rotation in $T$ unaffected and commutes with the suppression and insertion of the nodes of $S$ corresponding to the intermediate line collision.
    Thus, the restrictions differ by the same line reassociation.
    In all cases, $\pi(B)$ and $\pi(B')$ are either equal or adjacent.
\end{claimproof}

\begin{claim}
\label{claim:fiber-path}
    Every fiber of $\pi$ induces a path.
\end{claim}
\begin{claimproof}
    Let $T$ and $S$ be the two trees associated with a vertex $\bar B$ of $\cA_{\overline{\mathbf m}}$.
    If $\overline{\mathbf m}=\mathbf 0$, then by \cref{lem:tree_characterization}, $\bar B$ has a unique lift, obtained by introducing a block $(L,\{p\})$ for every node $L$ of $T$ containing $\ell_a$.
    Thus, the claim holds trivially in this case.

    Suppose now that $\overline{\mathbf m}\neq\mathbf 0$.
    Since $\pi$ only deletes $p$, every lift $B\in\pi^{-1}(\bar B)$ is obtained by reinserting $p$ as the topmost point on $\ell_a$ and choosing how $p$ is bracketed.
    Let $S[a]$ be the subtree obtained from $S$ by removing every node $(L,P)$ with $\ell_a\notin L$.
    Since the set of lines of each block is contained in that of its parent, $S[a]$ is a connected subtree containing the root of $S$.

    The idea is to construct the fiber path by walking around the boundary of $S[a]$, which we refer to as the \defn{boundary walk}.
    If $b>1$, let $q=p_{a,b-1}$ be the topmost point on $\ell_a$ in the smaller arrangement, and let $D_q=(\{\ell_a\},\{q\})$.
    We start on the right side of $D_q$ if $b>1$, and on the left side of the root of $S[a]$ otherwise.
    We then walk around the boundary of $S[a]$, visiting the children of each node in their order, until we reach the right side of the root.
    As we show below, each visit to the left or right side of a node corresponds to a unique lift of $\bar B$.
    See \cref{fig:proj}.

    More precisely, for each node $D=(L,P)$ of $S[a]$, we define two candidate lifts $B^\downarrow(D)$ and $B^\uparrow(D)$, corresponding to the left and right sides of $D$, respectively.
    In both cases, we introduce a new node $(L,P\cup\{p\})$ between $D$ and its parent, or as the new root if $D$ is the root of $S$.
    This new node has two children, namely $D$ and a new node $(L,\{p\})$.
    The latter is the root of a chain of nodes with point set $\{p\}$ whose sets of lines are precisely the nodes on the path from $L$ to $\{\ell_a\}$ in $T$.
    We also add $p$ to the point sets of all ancestors of the new node $(L,P\cup\{p\})$.
    For $B^\downarrow(D)$, we make $(L,\{p\})$ the first child and $D$ the second child, while for $B^\uparrow(D)$ we make $D$ the first child and $(L,\{p\})$ the second child.

    By construction, the resulting trees satisfy Properties~\ref{prop:tree_binary} and~\ref{prop:block_children} of \cref{lem:tree_characterization}, and their restriction gives the original trees $T$ and $S$.
    If $b=1$, every candidate also satisfies Property~\ref{prop:leaf_order}.
    If $b>1$, a candidate satisfies Property~\ref{prop:leaf_order} precisely when $p$ appears after $q$ in the leaf order, that is, when its corresponding visit is on or after the right side of $D_q$ in the boundary walk from the left side of the root to its right side.
    Hence, by \cref{lem:tree_characterization}, precisely the candidates encountered during our walk give lifts of $\bar B$.

    Conversely, consider any lift of $\bar B$ and the first node with two children on the path from the leaf corresponding to $p$ to the root of its tree of blocks.
    Its child not containing $p$ corresponds to a node $D$ of $S[a]$ after restriction.
    Moreover, the chain of nodes leading from its other child to the leaf corresponding to $p$ is uniquely determined by $T$.
    Hence, every lift is uniquely determined by the choice of $D$ and whether $p$ is placed before or after $D$.
    Consequently, our walk encounters every lift of $\bar B$ exactly once.

    It remains to show that any two consecutive lifts encountered during the walk differ by a flip.
    We distinguish the following cases according to the children of a node $D$ of $S[a]$ in $S$.
    \begin{itemize}
        \item Suppose $D$ has first child $E$ and second child $F$.
        By Property~\ref{prop:block_children} of \cref{lem:tree_characterization}, both children belong to $S[a]$.
        As we walk around $D$ and its children, we encounter the following pairs of consecutive lifts, provided that both lifts in each pair occur in our walk:
        \[
            (B^\downarrow(D),B^\downarrow(E)),\quad
            (B^\uparrow(E),B^\downarrow(F)),\quad
            (B^\uparrow(F),B^\uparrow(D)).
        \]
        In each pair, the two lifts differ by a point reassociation involving the subtrees rooted at $E$, $F$, and the block containing only $p$ with the same set of lines as $D$.

        \item Suppose $D$ has a single child $E$ belonging to $S[a]$.
        When descending from $D$ to $E$ and returning from $E$ to $D$, respectively, we encounter the pairs $(B^\downarrow(D),B^\downarrow(E))$ and $(B^\uparrow(E),B^\uparrow(D))$.
        In each pair, the two lifts differ by a point--line interchange.

        \item Suppose $D$ has a single child $E$ not belonging to $S[a]$.
        In this case, we walk directly from the left side of $D$ to its right side, encountering $B^\downarrow(D)$ and $B^\uparrow(D)$ consecutively if both occur in the walk.
        These two lifts differ by a height swap.
    \end{itemize}
    The only remaining possibility is that $D$ is a leaf of $S$ corresponding to a point on $\ell_a$, in which case $B^\downarrow(D)$ and $B^\uparrow(D)$ cannot both occur in our walk.
    Thus, consecutive lifts in the boundary walk are adjacent.

    Conversely, by the proof of \cref{claim:proj_edge}, any flip between two lifts of $\bar B$ is a point reassociation, a point--line interchange, or a height swap involving a group of points consisting only of $p$.
    Each such flip is one of those described above and hence joins consecutive lifts in the boundary walk.
    Thus, the fiber over $\bar B$ induces a path.
\end{claimproof}

\begin{claim}
    The sets of first and last vertices of the fiber paths constructed above each induce a copy of $\cA_{\overline{\mathbf m}}$.
\end{claim}
\begin{claimproof}
    For each maximal 2-bracketing $\bar B$, let $\bot(\bar B)$ and $\top(\bar B)$ denote the first and last vertices of its fiber path, respectively.
    If $\overline{\mathbf m}\neq\mathbf 0$, let $D_0$ be the root of $S_{\bar B}$.
    By our construction, $\top(\bar B)=B^\uparrow(D_0)$, whereas $\bot(\bar B)=B^\uparrow(D_q)$ if $b>1$, where $D_q=(\{\ell_a\},\{p_{a,b-1}\})$, and $\bot(\bar B)=B^\downarrow(D_0)$ otherwise.
    In other words, $\top(\bar B)$ is obtained by placing $p$ above all other points in the leaf order, while $\bot(\bar B)$ is obtained by merging $p$ with $q=p_{a,b-1}$ if $b>1$, or by placing $p$ below all other points in the leaf order if $b=1$.

    Now consider a flip between two maximal 2-bracketings $\bar B$ and $\bar B'$.
    We show that the same flip can be performed between $\top(\bar B)$ and $\top(\bar B')$, as well as between $\bot(\bar B)$ and $\bot(\bar B')$.
    For a flip leaving the tree of lines unchanged, this follows from the fact that placing $p$ above or below all other points leaves the original tree of blocks intact as a subtree, while merging $p$ with $q$ simply replaces the leaf corresponding to $q$ by a node with two leaves corresponding to $q$ and $p$, with the point sets of its ancestors updated accordingly.
    For a line reassociation, the same rotation of the tree of lines is possible in both endpoint lifts, since the insertion of $p$ creates no node with two children whose set of lines is the intermediate set of lines involved in the flip.
    If $p$ is placed above or below all other points, the corresponding modifications of the tree of blocks also update the chain of nodes with point set $\{p\}$, while if $p$ is merged with $q$, the new block is unaffected by the line reassociation.
    If $\overline{\mathbf m}=\mathbf 0$, the two endpoints of each fiber path coincide, and every flip in the smaller graph lifts to the same line reassociation in the larger graph.

    Conversely, by the first claim, adjacency between two distinct first vertices or two distinct last vertices implies adjacency between their restrictions.
    Hence, the restriction of $\pi$ to either set of endpoints is a graph isomorphism onto $\cA_{\overline{\mathbf m}}$.
\end{claimproof}

Together, the three claims establish that $\pi$ is a cylindrical projection.
\end{proof}

\subsection{Removing an empty line}
We now show that removing an empty outermost line from an arrangement with at most three points also induces a cylindrical projection.
This will help us establish several base cases in the subsequent sections.

\begin{lemma}
\label{lem:empty-line-proj}
    Suppose that an arrangement contains at most three points and at least two lines and that its leftmost or rightmost line contains no points.
    Then the restriction map obtained by removing this empty line is a cylindrical projection.
\end{lemma}

    \begin{figure}[ht]
        \centering
        \includegraphics[page=1,width=\textwidth]{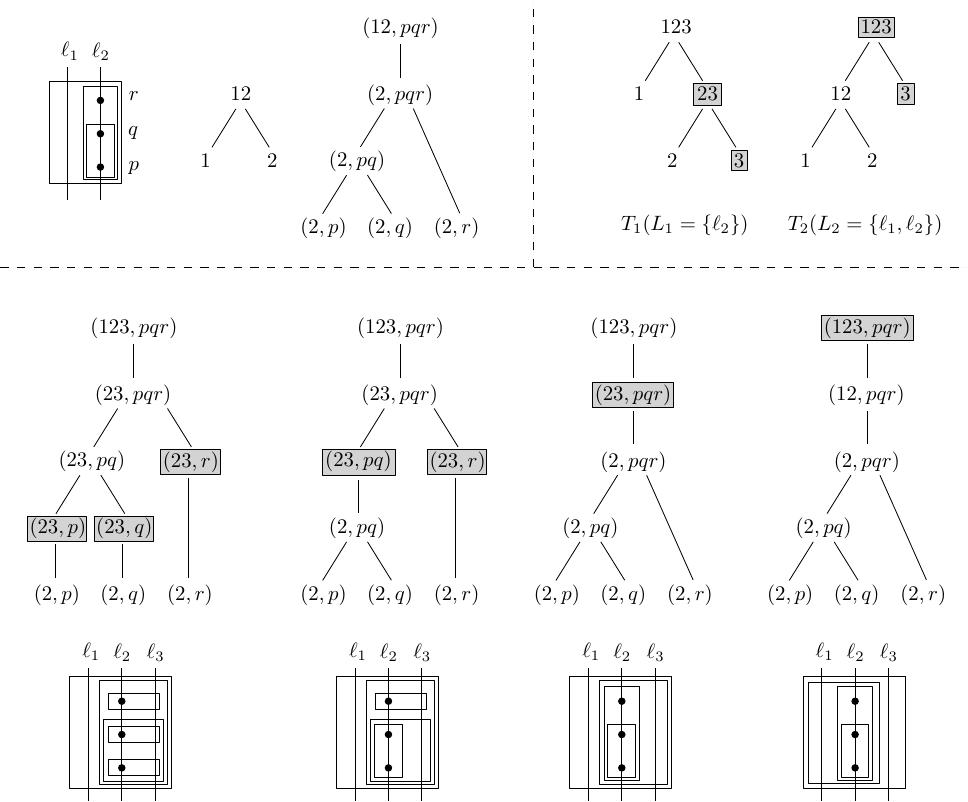}
        \caption{Construction of the fiber path obtained by reinserting the empty line $\ell_3$ into a $(0,3)$-arrangement.
        The top left panel shows the original arrangement and the corresponding trees $T$ and $S$.
        The top right panel shows the two possible extensions of $T$.
        The bottom panel shows the corresponding extensions of $S$ in the order in which they occur along the fiber path.
        Newly introduced nodes are shaded.}
        \label{fig:empty_line}
    \end{figure}

\begin{proof}
    By symmetry, we may assume that the rightmost line $\ell_k$ contains no points.
    Let $\sigma\colon V(\cA_{\vect{m}})\to V(\cA_{\overline{\vect{m}}})$ be the restriction map obtained by removing $\ell_k$ from the sets of lines of all blocks, and discarding blocks with empty sets of lines and duplicate blocks, where $\overline{\vect{m}}=(m_1,\ldots,m_{k-1})$.

    Removing an empty line does not change which groups of points collide with each other or their relative height order.
    It only changes the sets of lines at which these point collisions take place.
    In terms of the trees $T$ and $S$, the binary nodes of $S$, which correspond to collisions of two groups of points, are preserved.
    Only their sets of lines and the nodes with a single child may change.
    Hence, the resulting trees still satisfy the three properties of \cref{lem:tree_characterization}, and consequently, the restriction of a maximal 2-bracketing is again maximal.

    We first show that two adjacent maximal 2-bracketings restrict to either identical or adjacent maximal 2-bracketings.
    A point reassociation or a height swap remains a flip of the same type after removing $\ell_k$.
    A point--line interchange remains a point--line interchange unless the line collision involved in the flip is between a set of lines and $\{\ell_k\}$.
    In this case, removing $\ell_k$ eliminates this line collision, and the two restrictions are identical.
    Finally, consider a line reassociation involving three consecutive sets of lines $L_1,L_2,L_3$.
    If $L_3=\{\ell_k\}$, both bracketings $((L_1,L_2),L_3)$ and $(L_1,(L_2,L_3))$ restrict to $(L_1,L_2)$, and hence the two restricted 2-bracketings are identical.
    Otherwise, all three sets of lines remain nonempty after restriction, and the two restrictions still differ by the same line reassociation.

    We now describe the fiber paths of $\sigma$.
    Consider a maximal 2-bracketing $\bar B$ of the smaller arrangement and let $T$ and $S$ be its corresponding trees.
    We first describe how to extend $T$ and then how to extend $S$.
    See \cref{fig:empty_line} for an illustration.

    Let $L_1\subsetneq\cdots\subsetneq L_s$ be the nodes on the path from the leaf $\{\ell_{k-1}\}$ to the root of $T$, in this order.
    To extend $T$, we choose one of these nodes $L_i$ and introduce a new node $L'_i=L_i\cup\{\ell_k\}$ between $L_i$ and its parent (or as the new root if $L_i$ is the root).
    The new node has two children, namely $L_i$ and $\{\ell_k\}$.
    We also add $\ell_k$ to the sets of lines of all ancestors of the new node.
    These are precisely the ways of extending $T$ to a maximal bracketing of the lines of the larger arrangement.

    For each such extension of $T$, we now consider the possible extensions of $S$.
    We add $\ell_k$ to the set of lines of every node of $S$ whose set of lines properly contains $L_i$.
    For the nodes whose set of lines is $L_i$, we need to decide which collisions between groups of points take place before or after the collision of $L_i$ with $\{\ell_k\}$.

    Let $t_i$ be the number of nodes of $S$ with two children and set of lines $L_i$.
    Note that for such a node, each of its two children must contain a point.
    Since the arrangement contains at most three points, we have $t_i\leq 2$, and if there are two such nodes, one is an ancestor of the other.
    Hence, the corresponding collisions must take place in a particular order.
    Let $D_1,\ldots,D_{t_i}$ be these nodes, ordered from descendant to ancestor in $S$.
    For each $j\in\{0,\ldots,t_i\}$, we perform the collisions corresponding to $D_1,\ldots,D_j$ before the collision of $L_i$ with $\{\ell_k\}$, and the remaining ones afterwards.
    Equivalently, we retain the set of lines $L_i$ for $D_1,\ldots,D_j$ and replace it by $L'_i$ for $D_{j+1},\ldots,D_{t_i}$.
    After that, for every node $(L_i,P)$ whose parent has a different set of lines, we subdivide the edge to its parent by introducing a node $(L'_i,P)$.
    If the root of $S$ still has set of lines $L_i$, we introduce $(L'_i,P)$ as its new parent and hence as the new root.
    By \cref{lem:tree_characterization}, these extensions give precisely the $t_i+1$ possible lifts for the chosen insertion position $L_i$.
    We order these lifts by increasing $j$, so that consecutive lifts differ by a point--line interchange.

    For two successive insertion positions $L_i$ and $L_{i+1}$, the corresponding bracketings of the lines differ by the exchange $L_i'\longleftrightarrow L_{i+1}$.
    By our choice of ordering, neither of these two sets of lines is involved in a collision between groups of points in the corresponding lifts.
    Hence, the last lift for $L_i$ and the first lift for $L_{i+1}$ are adjacent by a line reassociation.
    Thus, the lifts in this order form a fiber path.

    Finally, the first vertex of the fiber path over $\bar B$ is obtained by first colliding $\ell_k$ with $\ell_{k-1}$ and then treating these two lines as a single line in all subsequent collisions.
    The last vertex is obtained by colliding $\ell_k$ with all other lines after all collisions of $\bar B$ have taken place.
    For the first vertices, any flip in the smaller arrangement can be performed by treating $\ell_{k-1}$ and $\ell_k$ as a single line.
    For the last vertices, any such flip can be performed before the final collision with $\ell_k$.
    Conversely, adjacency between two distinct first vertices or two distinct last vertices implies adjacency between their restrictions, as shown above.
    Hence, the first and last vertices of the fiber paths each induce a copy of $\cA_{\overline{\vect{m}}}$.
    This completes the proof that $\sigma$ is a cylindrical projection.
\end{proof}

\begin{figure}[ht]
    \centering
    \includegraphics[scale=0.8]{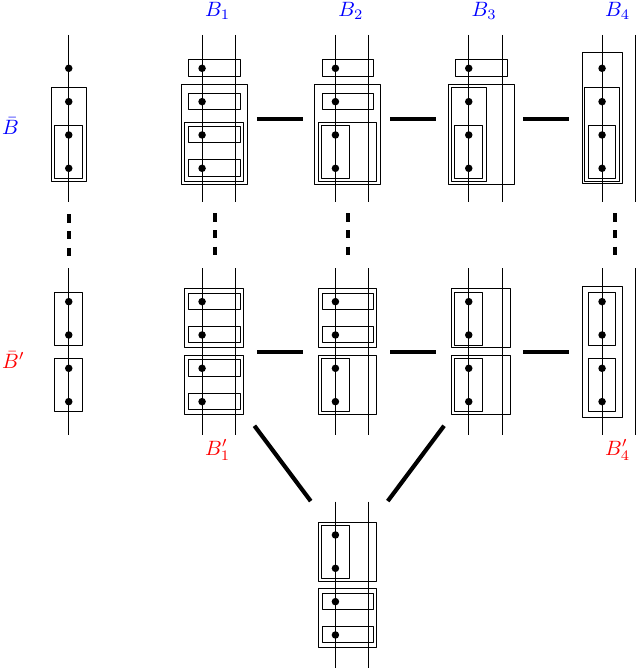}
    \caption{Two fibers of the map obtained by removing the empty line from a $(4,0)$-arrangement.
    The lifts of $\bar{B}$ form the path $(B_1, B_2, B_3, B_4)$.
    Since $\bar{B}$ and $\bar{B}'$ are adjacent, the endpoints of the fiber path over $\bar{B}'$ must be $B'_1$ and $B'_4$, which are the only lifts of $\bar{B}'$ adjacent to $B_1$ and $B_4$, respectively.
    However, there is no such spanning path of the fiber of $\bar{B}'$.
    }
    \label{fig:counterexample}
\end{figure}

Note that \cref{lem:empty-line-proj} cannot be extended to arrangements with at least four points; see \cref{fig:counterexample} for a counterexample.

\section{Parity of vertex counts}
\label{sec:count}

By \cref{prop:ham}, a Hamilton cycle in a 2-associahedron can be lifted directly whenever its number of vertices is even.
In this section, we investigate the parity of the number of vertices of 2-associahedra and identify the cases in which the construction may require a phase-switching edge.

For a nonnegative integer $r$, let $N_\vect{m}(r)$ count the ways of performing collisions such that all lines have collided and exactly $r$ groups of points remain.
More precisely, we count the choices of a maximal bracketing of the lines, an ordered partition of $\mathcal P$ into $r$ nonempty sets $P_1,\ldots,P_r$ respecting the order of points on each line, and a maximal 2-bracketing of each arrangement $(\mathcal L,P_i)$ inducing the chosen bracketing of the lines.
In particular, $N_\vect{m}(0)=\Cat_{k-1}$ if $\vect{m}=\mathbf{0}$, and $N_\vect{m}(0)=0$ otherwise.
Moreover, $N_\vect{m}(1)=|V(\cA_\vect{m})|$ whenever $\vect{m}\neq\mathbf{0}$.

Let $B(r,s)$ denote the number of ordered binary forests with $r$ roots and $s$ leaves, in which every internal node has exactly two children.
In particular, $B(0,0)=1$ and $B(0,s)=0$ for $s>0$.

\begin{lemma}
\label{lem:binary-forest-parity}
    Let $r$ be a power of two.
    Then $B(r,s)$ is odd if and only if $s$ is a power of two and $s\geq r$.
\end{lemma}
\begin{proof}
    A binary forest with $r$ roots is an ordered $r$-tuple of binary trees, hence
    \[
        B(r,s)
        =
        \sum_{\substack{s_1+\cdots+s_r=s\\ s_i\geq 1}}
        \Cat_{s_1-1}\cdots \Cat_{s_r-1}.
    \]
    Modulo $2$, \cref{lem:binary-tree-parity} shows that only terms for which every $s_i$ is a power of two can contribute.
    Partition these compositions into classes, where two compositions belong to the same class if one can be obtained from the other by cyclically shifting its entries.
    The size of each class divides $r$, since after $r$ cyclic shifts we return to the original composition.
    Since $r$ is a power of two, every class has even size unless it consists of a single tuple.
    The latter occurs precisely for compositions $(s_1,\ldots,s_r)$ where $s_1=\cdots=s_r=2^t$ for some nonnegative integer $t$.
    Hence, the number of compositions is odd if and only if $s=r2^t$ for some $t\geq 0$, or equivalently, $s$ is a power of two and $s\geq r$.
\end{proof}

\begin{lemma}
\label{prop:odd_count}
    If $r$ is a power of two and $N_\vect{m}(r)$ is odd, then $\vect{m}=(0^a,n,0^b)$, for $n$ a power of two and some nonnegative integers $a,b$.
    Further, if $n=2r$, then $a$ and $b$ are both even.
\end{lemma}
\begin{proof}
    We start with the following recurrence, which can be derived from the generating function identities of Bottman and Mavrides~\cite[Theorem~2.1]{MR5070738}.
    We give a direct combinatorial proof for completeness.

    For $k\geq 2$,
    \begin{equation}
    \label{eq:vx_count}
        N_\vect{m}(r)
        =
        \sum_{p=1}^{k-1}\sum_{r_L,r_R\geq 0}
        B(r,r_L+r_R)
        \binom{r_L+r_R}{r_L}
        N_{(m_1,\ldots,m_p)}(r_L)
        N_{(m_{p+1},\ldots,m_k)}(r_R).
    \end{equation}

    Indeed, $p$ here represents the last collision of lines, where a group of $p$ lines on the left merges with a group of $k-p$ lines on the right.
    Before this collision, suppose the left $p$ lines have $r_L$ maximal blocks that span all these lines, and the right $k-p$ lines have $r_R$ maximal blocks that span all those lines.
    Hence, for fixed $p,r_L,r_R$, the number of choices of the corresponding trees and forests for the left $p$ lines is $N_{(m_1,\ldots,m_p)}(r_L)$, and the number of choices for the right $k-p$ lines is $N_{(m_{p+1},\ldots,m_k)}(r_R)$.
    During the collision, we need to impose a height order on the $r_L+r_R$ blocks such that the order of the blocks on each side is preserved.
    Hence, there are $\binom{r_L+r_R}{r_L}$ such choices.
    Finally, we collide the $r_L+r_R$ blocks until there are only $r$ blocks.
    Each way of doing so corresponds to a binary forest with $r$ roots and $r_L+r_R$ leaves, and hence, there are $B(r,r_L+r_R)$ choices.

    We now prove the first assertion by induction on the number of lines.
    In the base case, there is only one line.
    In this case, we have $N_{(n)}(r)=B(r,n)$, and the assertion follows from \cref{lem:binary-forest-parity}.

    For the inductive step, if $N_\vect{m}(r)$ is odd, then at least one of the summands of \eqref{eq:vx_count} is odd.
    In that case, each factor of the summand has to be odd.
    By \cref{lem:binary-forest-parity}, this means that $r_L+r_R$ is a power of two.
    Further, if $r_L\geq 1$ and $r_R\geq 1$, then $\binom{r_L+r_R}{r_L}$ is even.
    Hence, one of $r_L$ and $r_R$ is zero, and the other is a power of two.
    Suppose $r_L=0$ and $r_R$ is a power of two; the other case is symmetric.

    The assumption that $r_L=0$ implies that $m_1=\cdots=m_p=0$.
    That means, the left side has no points, and only the lines can collide.
    In other words, $N_{(m_1,\ldots,m_p)}(r_L)=\Cat_{p-1}$.
    As $r_R$ is a power of two, by the inductive hypothesis, if $N_{(m_{p+1},\ldots,m_k)}(r_R)$ is odd, then $(m_{p+1},\ldots,m_k)$ has only one nonzero coordinate, and that coordinate $n$ is a power of two.
    This completes the proof of the first assertion.

    We now prove the second assertion, so suppose that $\vect{m}=(0^a,2r,0^b)$.
    Fix a tree $T$ describing the collisions of lines, and consider the path in $T$ from the leaf corresponding to the occupied line to the root.
    For each node on this path, we record the number of maximal blocks remaining after the corresponding collisions.
    At the occupied leaf, the initial $2r$ singleton blocks are combined into a binary forest, while at the root exactly $r$ blocks remain.

    By applying \cref{lem:binary-forest-parity} successively from the root towards the occupied leaf, we see that only sequences in which every recorded number is a power of two can contribute to the parity.
    Since the number of blocks starts at $2r$ and ends at $r$, there must be exactly one node on the path at which the number of blocks decreases from $2r$ to $r$.
    Conversely, each choice of such a node contributes an odd number of forests.

    Thus, modulo $2$, it suffices to count the pairs consisting of a tree $T$ and a distinguished node on the path from the occupied leaf to the root.
    Suppose the set of lines corresponding to the distinguished node contains $i$ lines to the left of the occupied line and $j$ lines to its right.
    There are $\Cat_{i+j}$ choices for the subtree rooted at this node and $\Cat_{a+b-i-j}$ choices for the tree obtained by contracting this subtree to a leaf.
    Hence,
    \[
        N_{(0^a,2r,0^b)}(r)
        \equiv
        \sum_{i=0}^{a}\sum_{j=0}^{b}
        \Cat_{i+j}\Cat_{a+b-i-j}
        \pmod{2}.
    \]
    Pairing each summand indexed by $(i,j)$ with the summand indexed by $(a-i,b-j)$, we see that only fixed points of this pairing can contribute to the parity.
    Such a fixed point exists only if both $a$ and $b$ are even.
    This completes the proof.
\end{proof}

Since $|V(\cA_\vect{m})|=N_\vect{m}(1)$ for $\vect{m}\neq\mathbf{0}$, the following is immediate.

\begin{corollary}
\label{cor:parity_count}
    We have the following:
    \begin{itemize}
        \item If $\vect{m}$ has at least two nonzero coordinates, then $\cA_\vect{m}$ has an even number of vertices.
        \item If $\vect{m}$ has exactly one nonzero coordinate and $\cA_\vect{m}$ has an odd number of vertices, then the number of points is a power of two.
    \end{itemize}
\end{corollary}

\section{Hamiltonicity of concentrated 2-associahedra}
\label{sec:concentrated}
In this section, we prove the following result.

\thmconcen*

For nonnegative integers $a,b$ and a positive integer $n$, let $\cC_{a,b}(n)=\cA_{(0^a,n,0^b)}$.
Let $k=a+b+1$ and $h=a+1$, so $\ell_h$ is the occupied line.
Let $p_1,\ldots,p_n$ denote the points $p_{h,1},\ldots,p_{h,n}$ ordered from bottom to top on that line.
For $n\geq 2$, let $\pi_n\colon V(\cC_{a,b}(n))\to V(\cC_{a,b}(n-1))$ be the cylindrical projection obtained by removing $p_n$.
Note that $\cC_{a,b}(1)$ is the classical associahedron $\cA_k$ on $k$ ordered lines, and that $\cC_{0,0}(n)$ is the classical associahedron $\cA_n$ on $n$ ordered points.
The case $k=1$ therefore follows from \cref{thm:assoc_cycle} and the observation that $\cA_1$ and $\cA_2$ are singletons and $\cA_3$ is an edge.
Hence, we may assume that $k\geq 2$.

For the remainder of this section, we first establish the Hamiltonicity of $\cC_{a,b}(2)$ and $\cC_{a,b}(3)$ using cylindrical projections obtained by removing empty outermost lines.
Then for larger numbers of points, we use cylindrical projections obtained by removing a topmost point and identify suitable phase-switching edges to overcome the parity obstruction when lifting Hamilton cycles.
Finally, we combine these results to prove \cref{thm:concen_ham}.

\subsection{Hamiltonicity for two and three points}

\begin{figure}[t]
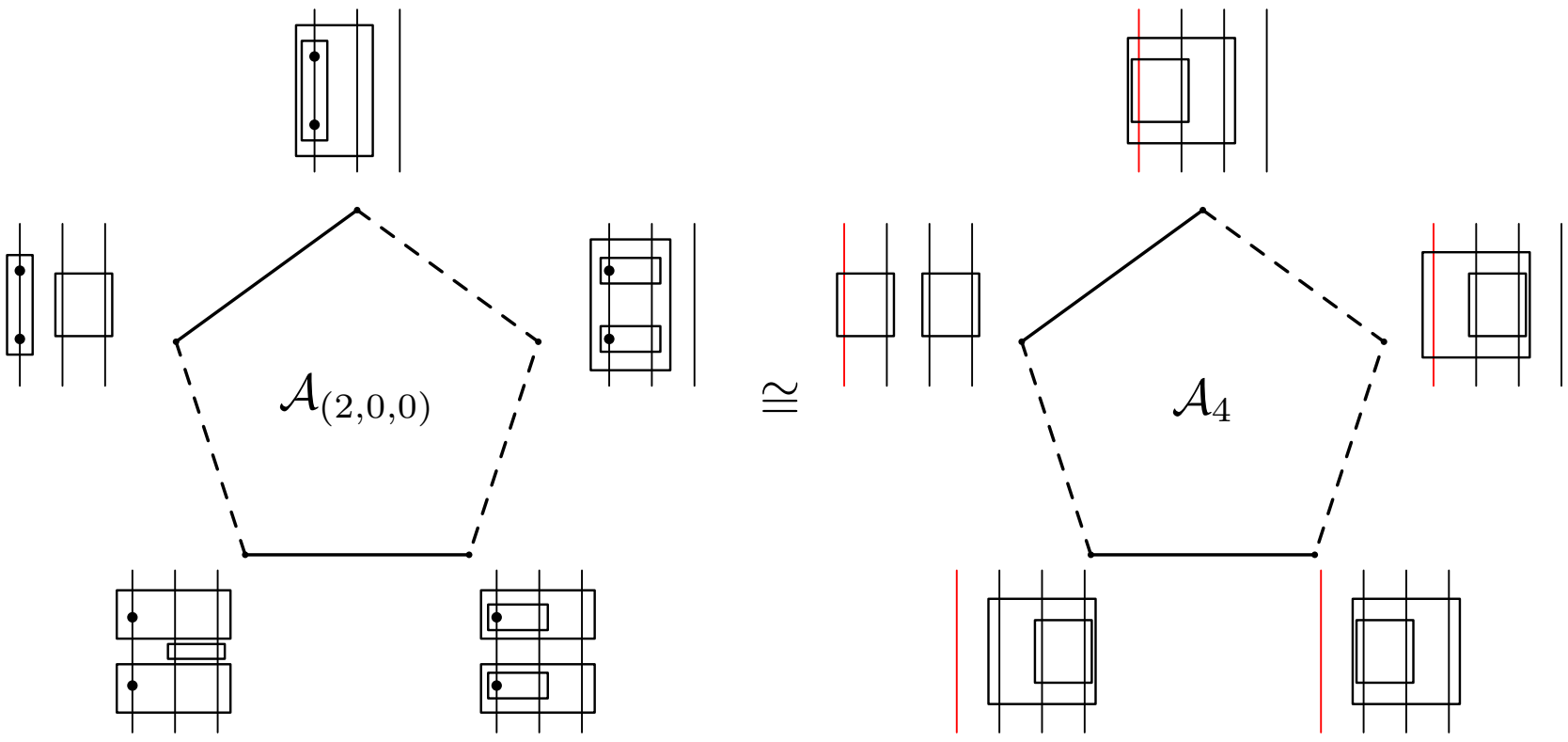

    \centering
    \figTwoPointIso
    \caption{The isomorphism between $\cA_{(2,0,0)}$ and $\cA_4$, obtained by replacing the two points with an additional outermost line.
    The dashed edges correspond to point--line interchanges on the left.}
    \label{fig:two_point_iso}
\end{figure}

\begin{lemma}
\label{prop:small-concentrated}
    Suppose $k=a+b+1\geq 2$.
    Then $\cC_{a,b}(2)$ is an edge if $k=2$ and is Hamiltonian otherwise.
    Moreover, $\cC_{a,b}(3)$ is Hamiltonian.
\end{lemma}

\begin{proof}
    We first make some observations on the number of vertices of these graphs.
    If $k=2$, then $\cC_{a,b}(2)$ consists of two vertices, corresponding to whether the two points collide before or after the two lines collide.
    These two vertices are adjacent by a point--line interchange.

    Note that every fiber path of $\pi_n$ for $n\geq 2$ has at least two vertices, since $p_n$ may first collide with $p_{n-1}$ before any line collision or with all other points after all lines have collided.
    Since $\cC_{a,b}(1)=\cA_k$ has at least two vertices for $k\geq 3$, the graph $\cC_{a,b}(2)$ has at least four vertices for $k\geq 3$.
    Similarly, $\cC_{a,b}(3)$ has at least four vertices for $k\geq 2$.

    We now establish the Hamiltonicity of $\cC_{a,b}(2)$ for $k\geq 3$ by induction on $k$.
    If the occupied line is one of the outermost lines, then $\cC_{a,b}(2)$ is isomorphic to the classical associahedron $\cA_{k+1}$; see~\cref{fig:two_point_iso}.
    Indeed, each maximal 2-bracketing is uniquely determined by the maximal bracketing of the lines and the set of lines $J$ at which the two points collide.
    We encode this information by removing the points, introducing an additional outermost line next to the occupied line, and letting this new line first collide with $J$.
    This gives a bijection with the maximal bracketings of $k+1$ empty lines that also preserves adjacency between two maximal bracketings.
    Hence, the result follows from \cref{thm:assoc_cycle}.

    Suppose now that $a,b>0$.
    By \cref{prop:odd_count}, $\cC_{a,b}(2)$ can have an odd number of vertices only if both $a$ and $b$ are even.
    Hence, regardless of the parities of $a$ and $b$, we can always remove one of the two outermost lines such that at least one of the two parameters of the resulting concentrated 2-associahedron is odd.
    The smaller graph therefore has an even number of vertices and, by induction, is either an edge or Hamiltonian.
    Hence, by \cref{lem:empty-line-proj,prop:ham}, $\cC_{a,b}(2)$ is Hamiltonian.

    Finally, we consider $\cC_{a,b}(3)$.
    By \cref{cor:parity_count}, $\cC_{a,b}(3)$ always has an even number of vertices.
    By repeatedly removing empty outermost lines, we obtain a sequence of cylindrical projections ending at $\cC_{0,0}(3)=\cA_3$, which is an edge.
    By repeatedly applying \cref{prop:ham}, we obtain a Hamilton cycle of $\cC_{a,b}(3)$.
\end{proof}

\subsection{Phase-switching edges for higher values of $n$}
\label{subsec:concen_savior}

We now identify two edges on a single fiber path of $\pi_n$ such that at least one of them is a phase-switching edge for the next projection $\pi_{n+1}$.
This will allow us to overcome the parity obstruction in the subsequent induction.

Fix $n\geq 4$ and consider the cylindrical projection $\pi_n$.
Let $w^*$ be the maximal 2-bracketing of the arrangement with $n-1$ points on $\ell_h$ obtained as follows.
We first collide all points successively from top to bottom.
Starting from the occupied line $\ell_h$, we then collide it with the lines to its right, one at a time, and subsequently with the lines to its left, one at a time.
Let $\lambda_1,\ldots,\lambda_k$ be the lines in this order, with $\lambda_1=\ell_h$, and let $I_j:=\{\lambda_1,\ldots,\lambda_j\}$ for $1\leq j\leq k$.

In other words, the nontrivial point blocks and the blocks corresponding to the subsequent line collisions are, respectively,
\begin{align}
    (\{\ell_h\},\{p_i,\ldots,p_{n-1}\}), &\qquad i=n-2,\ldots,1,\label{eq:concen_point_collapse}\\
    (I_j,\{p_1,\ldots,p_{n-1}\}), &\qquad j=2,\ldots,k.\label{eq:concen_line_collapse}
\end{align}

We now describe the fiber path over $w^*$.
Recall from the proof of \cref{lem:proj} that, for concentrated arrangements, the lifts under $\pi_n$ correspond bijectively to the blocks containing $p_{n-1}$, ordered by inclusion.
In $w^*$, these are precisely the singleton block containing $p_{n-1}$ and the blocks in \eqref{eq:concen_point_collapse} and \eqref{eq:concen_line_collapse}.
Let $F_0,\ldots,F_{d-1}$ denote these blocks in increasing order of inclusion, where $d=n+k-2$.

Hence, the fiber path over $w^*$ is $R_n^\star=(x_0,\ldots,x_{d-1})$, where $x_t$ is the lift in which $p_n$ first collides with the points of $F_t$ on its set of lines.
In particular, $x_0$ is the endpoint in which $p_n$ and $p_{n-1}$ first collide on $\ell_h$.

For a block $F_j=(L,P)$, write $F_j^+=(L,P\cup\{p_n\})$.
We are particularly interested in the first two edges of this fiber path, namely $e_0:=x_0x_1$ and $e_1:=x_1x_2$.
For $t\in\{0,1\}$, the edge $e_t$ corresponds to the point reassociation exchanging $F_t^+$ and $F_{t+1}$.

We show that the ladders over these two edges in the next projection $\pi_{n+1}$ contain spanning almost-square ladders whose numbers of rungs differ by one.

\begin{figure}
    \centering
    \includegraphics[scale = 0.8, page=2]{concen_saviour} \\[3em]
    \includegraphics[scale = 0.8, page=1]{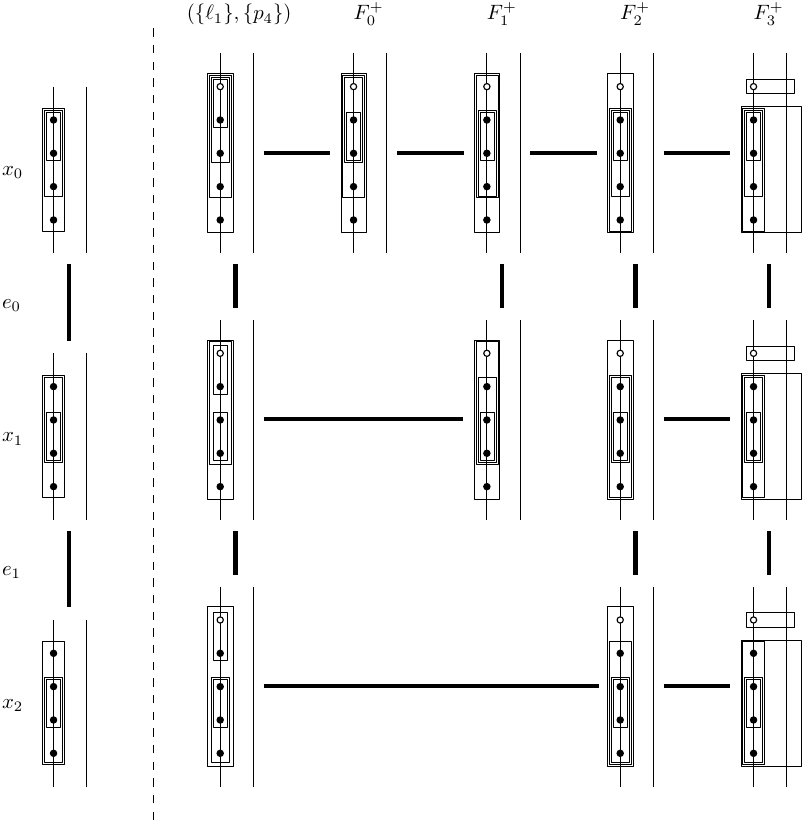}
    \caption{Illustration of \cref{lem:concen-ladder} for $n=4$ and $k=2$.
    The boundary walks (top) determine the fiber paths (bottom).
    The ladder for $e_0$ has 4 rungs and that for $e_1$ has 3 rungs.}
    \label{fig:concen_saviour}
\end{figure}

\begin{lemma}
\label{lem:concen-ladder}
    In the next projection $\pi_{n+1}$, the ladder $L_{\pi_{n+1}}(e_t)$ contains a spanning almost-square ladder with $r=d-t$ rungs for $t\in\{0,1\}$.
    More precisely, writing the fiber paths over $x_t$ and $x_{t+1}$ as $(y_0,\ldots,y_r)$ and $(y'_0,\ldots,y'_{r-1})$, respectively, the rungs of this ladder are $y_0y'_0$ and $y_iy'_{i-1}$ for $2\leq i\leq r$.
    Hence, the first cell of this ladder is a pentagon and every remaining cell is a square.
\end{lemma}
\begin{proof}
    Recall the construction of the fiber paths via the boundary walk in \cref{claim:fiber-path}.
    Since all points lie on $\ell_h$, we have $S[h]=S$, and the leaf corresponding to the topmost point is the rightmost leaf of $S$.
    Hence, the boundary walk simply follows the path from this leaf to the root, visiting the right side of each node.

    Consider the trees $S_{x_t}$ and $S_{x_{t+1}}$ for $t\in\{0,1\}$.
    By the construction of $x_t$, the path from the leaf corresponding to $p_n$ to the root of $S_{x_t}$ consists of the nodes $(\{\ell_h\},\{p_n\}),F_t^+,F_{t+1}^+,\ldots,F_{d-1}^+$.
    The corresponding path in $S_{x_{t+1}}$ differs only in the absence of the node $F_t^+$.
    Hence, the boundary walks give fiber paths over $x_t$ and $x_{t+1}$ with $d-t+1=r+1$ and $d-t=r$ vertices, respectively.

    We now show that the lifts corresponding to the common nodes of these two boundary walks are adjacent.
    Recall that $x_t$ and $x_{t+1}$ differ by a point reassociation exchanging $F_t^+$ and $F_{t+1}$.
    If $p_{n+1}$ first collides with $p_n$, the point reassociation remains possible by treating these two points as a single group.
    For any other common block $F_j^+$ with $j\geq t+1$, both $F_t^+$ and $F_{t+1}$ are properly contained in $F_j^+$.
    Hence, inserting $p_{n+1}$ at $F_j^+$ leaves the two blocks involved in the point reassociation unchanged.
    In either case, the corresponding lifts are adjacent by a point reassociation.
    This gives the rungs $y_0y'_0$ and $y_iy'_{i-1}$ for $2\leq i\leq r$, which together with the two fiber paths form the claimed spanning almost-square ladder.
\end{proof}

The following corollary follows immediately from \cref{cor:basic_savior} and the number of rungs of the spanning almost-square ladder stated in \cref{lem:concen-ladder}.

\begin{corollary}
\label{cor:concen_savior}
    If $n+k$ is odd, then $e_0$ is a phase-switching edge for $\pi_{n+1}$.
    Otherwise, $e_1$ is a phase-switching edge for $\pi_{n+1}$.
\end{corollary}

\subsection{Proof of \cref{thm:concen_ham}}

We prove the result for $\cC_{a,b}(n)$ by induction on $n$.
As noted above, we may assume that $k\geq 2$.
For $n=1$, the result follows from \cref{thm:assoc_cycle}.
For $n\in\{2,3\}$, the result follows from \cref{prop:small-concentrated}.

Suppose now that $n\geq4$.
If $\cC_{a,b}(n-1)$ has an even number of vertices, then by induction and \cref{prop:ham}, $\cC_{a,b}(n)$ is Hamiltonian.
Otherwise, by \cref{cor:parity_count}, $n-1$ is a power of two, so $n-1\geq4$ and $\cC_{a,b}(n-2)$ has an even number of vertices.
Therefore, the constructed Hamilton cycle of $\cC_{a,b}(n-1)$ contains every edge of every fiber path of $\pi_{n-1}$.
In particular, it contains both $e_0$ and $e_1$ of the fiber path $R^\star_{n-1}$.
As one of these edges is phase-switching for $\pi_n$ by \cref{cor:concen_savior}, \cref{lem:savior} implies that $\cC_{a,b}(n)$ is Hamiltonian.

\section{Hamiltonicity of non-concentrated 2-associahedra}
\label{sec:noncon}
In this section, we prove the following result.

\thmnonconcen*

Since non-concentrated arrangements have at least two nonempty lines, their graphs have an even number of vertices by \cref{cor:parity_count}.
This allows us to reduce the proof of \cref{thm:nonconcen_ham} to the case of exactly two nonempty lines, each containing a single point.

\begin{figure}[t]
    \centering
    \includegraphics[scale=0.75]{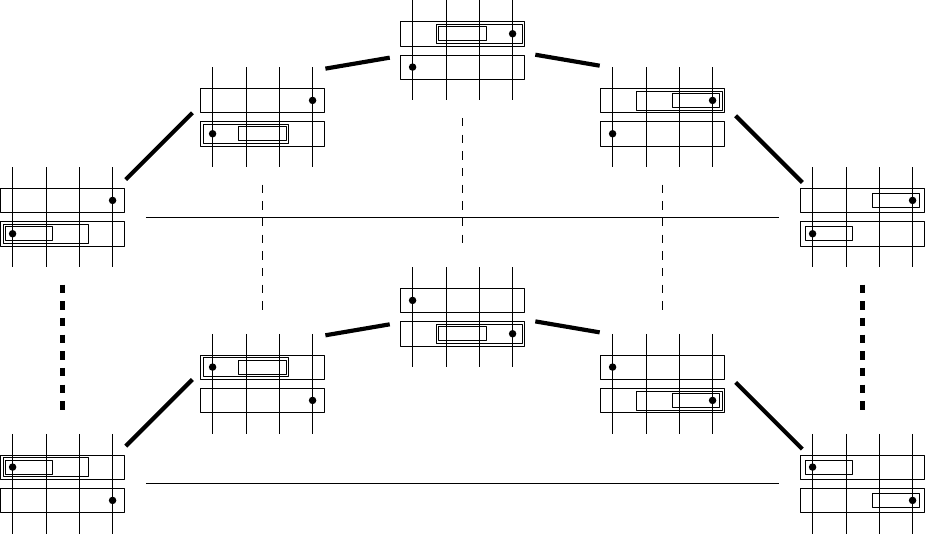}
    \caption{A Hamilton cycle (bold edges) of $\cA_{(1,0,0,1)}$.
    The two copies of $\cA_4$ differ only in the height order of the two points, and corresponding vertices are adjacent by a height swap.}
    \label{fig:prism}
\end{figure}

\begin{lemma}
\label{prop:two-separated-points}
    The graph of a 2-associahedron on $k$ lines with exactly two nonempty lines, each containing a single point, is an edge if $k=2$ and is Hamiltonian if $k\geq 3$.
\end{lemma}
\begin{proof}
    We first consider the case in which the two points are on the first and last lines.
    In this case, the two points cannot collide until all the lines have collided.
    Hence, for each maximal bracketing of the lines, there are exactly two maximal 2-bracketings, corresponding to the two possible height orders of the points.
    See \cref{fig:prism}.
    For each of the two height orders, the corresponding maximal 2-bracketings induce a copy of the classical associahedron $\cA_k$, with edges corresponding to line reassociations.
    A height swap gives an edge between the corresponding vertices of the two copies.
    If $k=2$, the graph is therefore an edge.
    Otherwise, we take a Hamilton path in one copy of $\cA_k$, traverse it in reverse order in the other copy, and join their corresponding endpoints to obtain a Hamilton cycle.

    If the two points are not on the first and last lines, then at least one of the outermost lines is empty.
    By \cref{lem:empty-line-proj}, removing this line gives a cylindrical projection onto a smaller 2-associahedron with two nonempty lines, each containing a single point.
    By induction on $k$, the graph of the smaller 2-associahedron is either an edge or Hamiltonian, and by \cref{cor:parity_count}, it has an even number of vertices.
    Moreover, every fiber path has at least two vertices, since the empty line can be collided with its neighboring line first or with all other lines last.
    Hence, by \cref{prop:ham}, the graph of the larger 2-associahedron is Hamiltonian.
\end{proof}

\begin{proof}[Proof of \cref{thm:nonconcen_ham}]
    We proceed by induction on the number of points.
    The base case of two nonempty lines, each containing a single point, holds by \cref{prop:two-separated-points}.
    Suppose there are at least three points and at least two lines contain points.
    We can then remove the topmost point from a line such that at least two lines still contain points in the smaller arrangement.
    By induction and \cref{cor:parity_count}, the graph of the smaller arrangement is either an edge or Hamiltonian and has an even number of vertices.
    If the point was removed from a line containing other points, it can be reinserted to collide with the topmost point on that line before the line collides with any other line, or to collide with all other points after all the lines have collided.
    Otherwise, it can be reinserted above or below all other points.
    In either case, every fiber of the cylindrical projection has at least two vertices, and hence the graph of the larger arrangement has at least three vertices and is Hamiltonian by \cref{prop:ham}.
\end{proof}

\section{Generation algorithms}
\label{sec:algo}

We now describe how to generate maximal 2-bracketings in Gray code order by greedily performing flips according to priorities assigned to the points and lines.

\subsection{Generating Hamilton paths}

\subparagraph{Preprocessing.}
We assign decreasing priorities to the points in reverse lexicographic order of their indices, followed by the lines from right to left.

\subparagraph{Initialization.}
Starting with the leftmost line, we insert the remaining elements in increasing order of priority and direct them forwards.
Each newly inserted line first collides with its neighboring line.
Each newly inserted point first collides with the topmost existing point on its line, if any, before any line collision involving that line.
Otherwise, we place it below all existing points and let it collide with the block containing all existing lines and points, if any, after all other collisions.

\subparagraph{Moving elements.}
For an element of priority $i$, consider the restriction of the current maximal 2-bracketing to the arrangement induced by all elements of priorities at most $i$.
Moving the element means advancing along the fiber path of the cylindrical projection onto the arrangement induced by elements of lower priority.
The forward direction follows the fiber path constructions in \cref{lem:proj,lem:empty-line-proj}, and the backward direction follows them in reverse.
An element is movable if its fiber path can be advanced in its current direction.
Both movability and the corresponding flip can be determined directly from the trees $T$ and $S$ of the restricted 2-bracketing.

\subparagraph{Greedy generation of Hamilton paths.}
We use the following algorithm, analogous to Algorithm J of Hartung, Hoang, Mütze, and Williams~\cite{MR4391718}.

\begin{algo}{Algorithm A}{Greedy flips}
Generates all maximal 2-bracketings of a given arrangement.

\smallskip
\noindent
\textbf{A1. [Initialize]}
Visit the initial maximal 2-bracketing.

\smallskip
\noindent
\textbf{A2. [Flip]}
Consider the elements in decreasing order of priority.
If an element is movable in its current direction, perform the corresponding flip, visit the resulting maximal 2-bracketing, and repeat A2.
Otherwise, reverse its direction and continue with the element of next lower priority.
If no element is movable, terminate.
\medskip
\end{algo}

Whenever an element is moved, all higher-priority elements are at endpoints of their respective fiber paths.
Hence, by Property~3 of \cref{def:cylindrical}, the flip of the restricted 2-bracketing extends to a flip of the full 2-bracketing.
Since the greedy rule ensures that the fiber paths are traversed in alternating directions, Algorithm~A generates precisely the Hamilton path described in the proof of \cref{prop:ham}.

\subsection{Generating Hamilton cycles}
\label{sec:algo_cycles}

To generate Hamilton cycles, we modify the priority assignment, initialization, and flip rule of Algorithm~A.

\subparagraph{Preprocessing.}
We assign decreasing priorities to the elements by successively removing them as follows, treating arrangements with no points, only one point, or only one line as classical associahedra.

\begin{itemize}
    \item For a classical associahedron, remove the points in decreasing order of their indices until at most four points remain.

    \item For a non-concentrated arrangement, retain the bottommost point on each of the leftmost and rightmost nonempty lines, remove all other points in reverse lexicographic order of their indices, and then remove all empty outermost lines.

    \item For a concentrated arrangement with at least three points, remove the topmost points until three points remain, and then remove all empty outermost lines, starting with those to the left of the occupied line.

    \item For a concentrated arrangement with two points, remove empty outermost lines as in the proof of \cref{prop:small-concentrated} until the occupied line is outermost, and continue as for a classical associahedron using the isomorphism established there.
\end{itemize}

We assign priority zero to the elements retained in the base arrangement and determine the parity of the number of vertices of each intermediate graph using \cref{sec:count}.

\subparagraph{Base cases.}
We generate the base graphs as follows.

\begin{itemize}
    \item For $\cA_1$ and $\cA_2$, visit the unique vertex.
    For $\cA_3$ and $\cA_4$, traverse the edge and the $5$-cycle, respectively, starting at the bracketing in which the points collide successively in decreasing order of their indices.
    For $\cA_4$, choose the orientation in which the first flip exchanges $[3,4]$ and $[2,3]$.

    \item For a non-concentrated base arrangement, fix a height order of the two points, apply Algorithm~A to the lines, perform a height swap, and traverse the resulting path in reverse order.

    \item For the remaining concentrated base arrangement, traverse the edge of $\cA_3$ starting at the bracketing in which the points collide successively from top to bottom.
\end{itemize}

\subparagraph{Initialization.}
We extend the initial bracketing of the base arrangement as for Algorithm~A, except that in concentrated arrangements with at least three points, each inserted empty line collides with all existing lines last and is directed backwards.
Consequently, in these arrangements, all points collide before the occupied line successively collides with the lines to its right and then to its left.

\subparagraph{Phase-switching.}
We traverse the fiber paths as in Algorithm~A unless the smaller graph has an odd number of vertices.
In this case, let $v_1,\ldots,v_t$ denote its vertices in generation order and $R_q$ the fiber path over $v_q$.
We choose a phase-switching edge $v_jv_{j+1}$ as follows.

\begin{itemize}
    \item For a classical associahedron $\cA_s$, choose $j=1$.
    The first flip exchanges $[s-1,s]$ and $[s-2,s-1]$ by our choice of orientation for $\cA_4$ and, for $s>4$, by the forward traversal of the first fiber path, since $\cA_{s-1}$ has an even number of vertices.

    \item For a concentrated 2-associahedron $\cC_{a,b}(s)$, our initialization and the even number of vertices of $\cC_{a,b}(s-1)$ ensure that generation begins with the forward traversal of the fiber path containing the two edges identified in \cref{cor:concen_savior}.
    Accordingly, choose $j=1$ if $s+k$ is odd and $j=2$ otherwise.
\end{itemize}

\begin{figure}[t]
    \centering
    \includegraphics[scale=0.8]{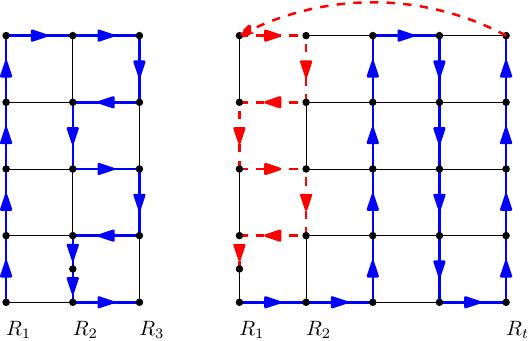}
    \caption{Illustration of the phase-switching traversal for $j=2$ (left) and $j=1$ (right).
    For $j=2$, we traverse $R_1$ forwards before entering $Q$.
    For $j=1$, we first cross a rung of $Q$ and traverse the remaining fibers (blue), followed by the deferred segment of $Q$, entered via the closing edge of the smaller Hamilton cycle (dashed red).}
    \label{fig:ladder-traversal}
\end{figure}

By \cref{claim:assoc_savior_edge,lem:concen-ladder}, in both cases the corresponding ladder contains a spanning odd almost-square ladder whose longer rail is $R_j$ and whose first cell in the forward direction is a pentagon.
We replace the ordinary traversal of $R_j$ and $R_{j+1}$ by the spanning path $Q$ from the last vertex of $R_j$ to the first vertex of $R_{j+1}$.
If $j=1$, we first cross the rung joining the first vertices of $R_1$ and $R_2$.
After traversing $R_t$, we enter the deferred segment of $Q$ via the lifted closing edge of the smaller Hamilton cycle and stop before returning to the first vertex of $R_1$; see \cref{fig:ladder-traversal}.
A phase-switching traversal is due upon entering $R_j$ or, for its deferred segment, upon exhausting $R_t$.
After the non-deferred part of $Q$ has been traversed, generation at lower priorities resumes from $v_{j+1}$.

\subparagraph{Greedy generation of Hamilton cycles.}
We use the following modification of Algorithm~A, omitting the closing flip of each generated Hamilton cycle.

\begin{algo}{Algorithm B}{Cyclic greedy flips}
Generates all maximal 2-bracketings of a given arrangement in cyclic Gray code order whenever its graph has at least three vertices.

\medskip
\noindent
\textbf{B1. [Initialize]}
Visit the initial maximal 2-bracketing.

\smallskip
\noindent
\textbf{B2. [Flip]}
Consider the priority levels above the lowest priority in decreasing order.
If a phase-switching traversal is due or in progress at the current level, perform its next flip.
Otherwise, if the current traversal is an ordinary fiber traversal and the element is movable in its current direction, perform the corresponding flip.
Otherwise, reverse the direction of the element after an ordinary fiber traversal, or direct it forwards after the non-deferred part of a phase-switching traversal, and continue with the next lower priority.
At the lowest priority level, perform the next flip of the prescribed base traversal, if any.
Whenever a flip is performed, visit the resulting maximal 2-bracketing and repeat B2.
If no flip is possible, terminate.
\medskip
\end{algo}

The correctness of Algorithm~B follows by induction on the number of priority levels, since the greedy rule realizes the constructions in \cref{prop:ham,lem:savior} and deferring a segment of $Q$ merely amounts to a cyclic shift of the resulting Hamilton cycle.

\subsection{History-free generation}
Neither algorithm needs to keep track of the previously generated maximal 2-bracketings.
Both algorithms maintain the trees $T$ and $S$ of the current maximal 2-bracketing and the priorities and directions of the elements.
Algorithm~B additionally maintains the parity information and, for each ongoing or deferred ladder traversal, the two vertices of the smaller graph defining the ladder and the current position along the traversal.

\section*{AI Statement}
We used ChatGPT to assist with computational experiments on 2-associahedra and to extract from Bottman~\cite{MR3924177} the tree-pair representation of the combinatorial description of maximal 2-bracketings and their flips that underlies our proofs.
ChatGPT was also used to discuss proof strategies, refine mathematical arguments, help formulate the generation algorithm in \cref{sec:algo_cycles}, prepare some figures, and improve the exposition.

\bibliography{biblio}

\end{document}